\documentclass[11pt,reqno]{amsart}
\usepackage[T1]{fontenc}
\usepackage{lmodern}
\usepackage{amsmath,amssymb,amsthm,mathtools}
\usepackage[margin=1.1in]{geometry}
\usepackage{microtype,booktabs}
\usepackage[colorlinks=true,linkcolor=blue,citecolor=blue,urlcolor=blue]{hyperref}
\usepackage{verbatim}
\hypersetup{pdftitle={Orbital stability and individual instability on the square 2-torus},pdfsubject={Quantitative orbital stability, invariant optimality, and L2 Lyapunov instability}}
\allowdisplaybreaks[2]
\newtheorem{theorem}{Theorem}[section]
\newtheorem{lemma}[theorem]{Lemma}
\newtheorem{proposition}[theorem]{Proposition}
\newtheorem{corollary}[theorem]{Corollary}
\theoremstyle{remark}
\newtheorem*{theoremA}{Theorem A}
\newtheorem{remark}[theorem]{Remark}

\numberwithin{equation}{section}

\newcommand{\dd}{\,\mathrm d}

\DeclareMathOperator{\dist}{dist}

\title[Stability and instability on the square torus]
{STABILITY AND INSTABILITY OF FIRST LAPLACIAN EIGENSTATES FOR THE EULER EQUATION ON A SQUARE 2-TORUS}

\author{Fatao Wang}
\address{School of Mathematical Sciences, Dalian University of Technology, Dalian 116024, PR China}
\email{wangfatao@mail.dlut.edu.cn}

\author{Xiaoxue Zhu}
\address{School of Mathematical Sciences, Dalian University of Technology, Dalian 116024, PR China}
\email{zxx12501032@mail.dlut.edu.cn}

\author{Bijun Zuo}
\address{College of Mathematical Sciences, Harbin Engineering University, Harbin  150001, PR China}
\email{bjzuo@amss.ac.cn}

\date{}

\begin{document}
\begin{abstract}
We establish improved quantitative orbital stability estimates for first Laplacian eigenstates of the two-dimensional incompressible Euler equation on the square torus, with zero spatial mean velocity.
For Yudovich solutions with initial $L^2$ distance $\varepsilon$ to the translation orbit, we improve the uniform-in-time orbital bounds from $\varepsilon^{1/2}$ to $\varepsilon^{4/5}$ for shear states and to $\varepsilon^{2/3}(\log(1/\varepsilon))^{1/3}$ for equal-amplitude cellular states.
The stability estimates follow from spectral control and lower bounds for the rearrangement distance.
We prove that both bounds are optimal for local comparisons between smooth equimeasurable vorticities with equal kinetic energy.
We further establish individual $L^2$ Lyapunov instability of every first eigenstate with two nonzero amplitudes by constructing exact traveling waves and using an approximation argument. 
This provides a partial negative answer to the question raised by Elgindi [\emph{Commun. Pure Appl. Anal.} \textbf{23} (2024), 1562--1568; \emph{Proc. Int. Congr. Math.} 2026, Vol.~5, 285--306] of whether orbital stability can be strengthened to Lyapunov stability of individual steady states. The corresponding question for shear flows remains unresolved.
\end{abstract}

\maketitle

\section{Introduction}
\subsection{Motivation}
We consider the two-dimensional incompressible inviscid fluid on the square torus $\mathbb T^2=(\mathbb R/2\pi\mathbb Z)^2$, equipped with the normalized Lebesgue measure $\dd\mu=(2\pi)^{-2}\dd x\dd y$. In vorticity form, the governing Euler equation reads
\begin{equation}\label{eq:euler}
\left\{
\begin{aligned}
&\partial_t\omega+\mathbf u\cdot\nabla\omega=0,\qquad (t,x,y)\in\mathbb R\times\mathbb T^2.\\
&\mathbf u=\nabla^\perp\mathsf G\omega,\\
&\int_{\mathbb T^2}\omega \,\dd\mu=0,
\end{aligned}
\right.
\end{equation}
where $\mathbf u:=(u_1,u_2)$ is the velocity field, $\omega:=\partial_xu_2-\partial_yu_1$ is the scalar vorticity, $\nabla^\perp=(\partial_y,-\partial_x)$ and $\mathsf G=(-\Delta)^{-1}$ denotes the inverse of $-\Delta $ subject to the mean-zero condition. On the torus, the vorticity determines the incompressible
velocity only up to a constant vector. The representation $\mathbf u=\nabla^\perp\mathsf G\omega$ selects the velocity with zero spatial mean. For every mean-zero $\omega_0\in L^\infty(\mathbb T^2)$, Yudovich's theory \cite{Yudovich} gives a unique global weak solution of \eqref{eq:euler} satisfying
\[
\omega\in C(\mathbb R;L^2(\mathbb T^2))\cap L^\infty(\mathbb R;L^\infty(\mathbb T^2)),
\qquad
\omega|_{t=0}=\omega_0.
\]

Write $\omega_t:=\omega(t,\cdot)$. The following two conservation laws for Yudovich solutions of \eqref{eq:euler} will be used throughout this paper; see \cite{MarchioroPulvirenti,WangZuo}. 
\begin{enumerate}
\item[\textup{(C1)}]
Conservation of kinetic energy:
\begin{equation}\label{eq:kinetic-energy}
E(\omega):=\frac12\int_{\mathbb T^2} \omega\mathsf G\omega\,\dd\mu,
\qquad
E(\omega_t)=E(\omega_0), \qquad \forall\,t\in\mathbb R.
\end{equation}

\item[\textup{(C2)}]
Conservation of the vorticity distribution:
\[
\mu\{\omega_t>c\}=\mu\{\omega_0>c\},
\qquad
\forall\,c\in\mathbb R,\quad t\in\mathbb R.
\]
\end{enumerate}
For a measurable function $f:\mathbb T^2\to\mathbb R$, define its rearrangement class by

\begin{equation}\label{eq:rearrangement-class}
\mathcal R_f:=
\left\{
g:\mathbb T^2\to\mathbb R
\text{ measurable}:
\mu\{g>c\}=\mu\{f>c\},
\ \forall c\in\mathbb R
\right\}.
\end{equation}
Functions $f$ and $g$ are called equimeasurable if $g\in\mathcal R_f$.
Thus \textup{(C2)} states that $\omega_t\in\mathcal R_{\omega_0}$ for all $t\in\mathbb R$. In particular, for every Borel function $F:\mathbb R\to\mathbb R$ with $F(\omega_0)\in L^1(\mathbb T^2)$, the Casimir functional
\begin{equation}\label{eq:casimir-functional}
\mathcal C_F(\omega):= \int_{\mathbb T^2}F(\omega)\,\dd\mu \qquad\text{satisfies}
\qquad
\mathcal C_F(\omega_t)=\mathcal C_F(\omega_0), \qquad \forall\,t\in\mathbb R.
\end{equation}

Our approach draws on Arnold's energy--Casimir method \cite{Arnold65,Arnold69} and variational methods based on vorticity rearrangements. Burton developed a theory of
maximization on rearrangement classes \cite{Burton87} and established nonlinear stability of strict kinetic energy extrema on such classes in bounded simply connected planar domains \cite{Burton05}. For a modern treatment of Arnold's variational principle, see \cite{GallaySverak}.

For first Laplacian eigenstates on a torus, the principal difficulty is to distinguish individual translation orbits within the first eigenspace. Wang and Zuo \cite{WangZuo} proved orbital stability in vorticity $L^p$, $1<p<\infty$, on rectangular and square tori by combining an energy maximization characterization on
rearrangement classes with compactness. Wang \cite{WangFlat} extended this qualitative stability result to flat tori of arbitrary shape, using a variational characterization and the finiteness of the translation orbits in each equimeasurable class of first eigenstates. Related methods have also proved effective on the sphere: Constantin and Germain \cite{ConstantinGermain} established an analogue of Arnold's stability criterion, while Cao, Wang, and
Zuo \cite{CaoWangZuo} proved orbital stability of degree-$2$ Rossby--Haurwitz waves through a variational characterization involving rearrangements.

Obtaining an explicit stability modulus requires quantitative control of these variational constraints. On the square torus, Wirosoetisno and Shepherd \cite{WirosoetisnoShepherd} used nonquadratic Casimirs to refine the control provided by energy and enstrophy. Elgindi \cite{Elgindi} obtained quantitative orbital $L^2$ estimates by combining the spectral energy--enstrophy estimate with a truncated quartic invariant that is continuous in $L^2$. Wang, Wang and Zhu \cite{WWZ} developed quantitative estimates on general flat tori, using spectral control and modified Casimirs to constrain the Fourier amplitudes. Quantitative estimates based on conserved quantities have also been obtained for Rossby--Haurwitz waves on the sphere \cite{DelgadinoMelzi} and for a family of explicit steady flows in a disk \cite{WangWangDisk}.

In the disk setting, Wang and Wang \cite{WangWangDisk} obtained stability estimates with exponent \(1\) at nonradial states and \(1/2\) at radial states. They subsequently improved the radial exponent to \(4/5\) by employing an adapted convex Casimir, conservation of the moment of impulse, and a boundary-layer estimate \cite{WangWangRadial}. These results further motivate the search for sharper quantitative stability estimates at degenerate steady states.

We now recall the setting and the quantitative result on the square torus that are most relevant to the present work. The first positive eigenvalue of \(-\Delta\) is \(\lambda_1=1\), and its eigenspace is
\begin{equation}\label{eq:E1}
\mathbf E_1 :=\operatorname{span}\{\cos x,\sin x,\cos y,\sin y\}.
\end{equation}
Every $f\in\mathbf E_1$ satisfies $\mathsf Gf=f$ and is therefore a steady solution of \eqref{eq:euler}. Up to a translation, every nonzero element of
$\mathbf E_1$ has the form
\begin{equation}\label{eq:reference}
\bar\omega(x,y):=a\cos x+b\cos y, \qquad a,b\ge0,\quad a+b>0.
\end{equation}
The cases $ab=0$ and $a=b>0$ correspond to shear flows and equal-amplitude cellular flows, respectively. The translation orbit of \(\bar\omega\) is
\begin{equation}\label{orb}
\mathcal O_{a,b} :=\left\{
a\cos(x-\theta_1)+b\cos(y-\theta_2):(\theta_1,\theta_2)\in\mathbb T^2\right\}.
\end{equation}
For $f\in L^2(\mathbb T^2)$, we define
\[
\operatorname{dist}_2(f,\mathcal O_{a,b}):=\inf_{g\in\mathcal O_{a,b}}\|f-g\|_{L^2(\mathbb T^2)}.
\]

The following result is due to Elgindi, expressed in our notation after rescaling the amplitudes. The same exponents hold on flat tori with a four-dimensional first eigenspace; see \cite[Theorem~5.2]{WWZ}.

\begin{theoremA}[{\cite[Theorem~1.3]{Elgindi}}]
Let $\bar\omega$ be given by \eqref{eq:reference}. There exists $C>0$, depending only on $a,b$, such that, for every sufficiently small $\varepsilon>0$, any smooth
mean-zero solution of \eqref{eq:euler} with
\[
\operatorname{dist}_2(\omega_0,\mathcal O_{a,b}) \le\varepsilon
\]
satisfies
\[
\sup_{t\in\mathbb R} \operatorname{dist}_2(\omega_t,\mathcal O_{a,b}) \le
\begin{cases}
C\varepsilon,
& ab>0,\quad a\ne b,\\
C\varepsilon^{1/2},
& ab=0\quad\text{or}\quad a=b>0.
\end{cases}
\]
\end{theoremA}

The preceding results lead to two natural questions:
\begin{enumerate}
\item[\textup{($\mathbf Q_1$)}] Can the exponent $1/2$ be improved at shear and equal-amplitude cellular states, as asked by Elgindi in \cite[Section~1.2]{Elgindi}? If so, what are the optimal quantitative bounds determined by conservation of energy and the vorticity distribution?

\item[\textup{($\mathbf Q_2$)}] Are orbitally stable first Laplacian eigenstates also Lyapunov stable as individual states in $L^2$ when the velocity has zero spatial mean? The distinction between orbital and individual stability is highlighted in \cite[Section~4.3]{ElgindiICM}.
\end{enumerate}

We answer \(\mathbf Q_1\) and give a negative answer to \(\mathbf Q_2\) for first eigenstates with two nonzero amplitudes. The shear case $ab=0$ in \(\mathbf Q_2\) is not resolved here. 
For \(\mathbf Q_1\), we improve the square-root bounds for Yudovich solutions to \(\varepsilon^{4/5}\) at shear states and \(\varepsilon^{2/3}(\log(e/\varepsilon))^{1/3}\) at equal-amplitude cellular states, uniformly in time. The improvements rely on quantitative comparisons of the full vorticity distributions through the quadratic Wasserstein distance. We further establish the optimality of these rates for local comparisons between smooth equimeasurable vorticities with equal kinetic energy. 
For \(\mathbf Q_2\), we construct exact traveling waves with arbitrarily small nonzero speed and zero spatial mean velocity. Together with an approximation argument, this yields individual \(L^2\) instability of every first eigenstate with two nonzero amplitudes, including the equal-amplitude case, while the resulting solutions remain uniformly close to the translation orbit \(\mathcal O_{a,b}\).

\subsection{Main results}
Our first result gives improved quantitative orbital stability for Yudovich solutions. For $a,b\ge0$ with $a+b>0$, define
\begin{equation}\label{eq:modulus}
m_{a,b}(r):=
\begin{cases}
r,
& ab>0,\quad a\ne b,\\
r^{4/5},
& ab=0,\\
r^{2/3}\bigl(\log(1/r)\bigr)^{1/3},
& a=b>0,
\end{cases}
\qquad 0<r\le\frac12,
\end{equation}
and set $m_{a,b}(0)=0$.

\begin{theorem}\label{thm:stability}
Fix $a,b\ge0$ with $a+b>0$, and let $\mathcal O_{a,b}$ be the translation orbit defined in \eqref{orb}. There exists a constant $C>0$, depending only on $a,b$,
such that, for every sufficiently small $\varepsilon>0$ and every mean-zero $\omega_0\in L^\infty(\mathbb T^2)$ satisfying
\[
\operatorname{dist}_2(\omega_0,\mathcal O_{a,b}) \le\varepsilon,
\]
the corresponding Yudovich solution of \eqref{eq:euler} satisfies
\begin{equation}\label{eq:orbitalbound}
\sup_{t\in\mathbb R} \operatorname{dist}_2(\omega_t,\mathcal O_{a,b}) \le C m_{a,b}(\varepsilon),
\end{equation}
where $m_{a,b}$ is defined in \eqref{eq:modulus}. 
\end{theorem}

For $ab>0$ and $a\ne b$, the linear modulus is optimal already at $t=0$. For shear and cellular states, the next result shows that no modulus of strictly smaller order can control local comparisons between equimeasurable vorticities with equal kinetic energy. We state the result for the normalized reference states.

\begin{theorem}
\label{thm:sharpness}
Let $\bar\omega$ be given by \eqref{eq:reference}, with $(a,b)\in\{(1,0),(1,1)\}$, and let $m_{a,b}$ be defined by \eqref{eq:modulus}.
Let $\widetilde m:[0,\infty)\to[0,\infty)$ satisfy
\[
\widetilde m(0)=0,\qquad\lim_{\varepsilon\downarrow0}\frac{\widetilde m(\varepsilon)}{m_{a,b}(\varepsilon)}=0.
\]
Then, for every $\delta>0$, there is no constant $C>0$ such that
\[
\dist_2(g,\mathcal O_{a,b})\le C \widetilde m\bigl(\|f-\bar\omega\|_{L^2(\mathbb T^2)}\bigr)
\]
for all mean-zero functions $f,g\in C^\infty(\mathbb T^2)$ satisfying 
\[
g\in\mathcal R_f,\qquad E(g)=E(f), 
\]
and
\[
\max\bigl\{\|f-\bar\omega\|_{L^2(\mathbb T^2)},\|g-\bar\omega\|_{L^2(\mathbb T^2)}\bigr\}<\delta.
\]
\end{theorem}

\begin{remark}
The optimality in Theorem~\ref{thm:sharpness} is understood with respect to local comparisons subject to equimeasurability and equality of kinetic energy. Since the constructed pairs need not lie on the same Euler trajectory, the optimality of the
stability moduli along actual Euler solutions remains a separate question.
\end{remark}

We finally address the stability of individual steady states with $a,b>0$. Exact traveling waves produce an order-one phase displacement while remaining uniformly close to the translation orbit.

\begin{theorem}\label{thm:instability}
Let \(\bar\omega\) be given by \eqref{eq:reference}. The following two assertions hold.
\begin{enumerate}
\item[\textup{(i)}]
If \(a>b>0\), there exist a constant \(C>0\) and smooth mean-zero profiles \(\Omega_c\), defined for sufficiently small \(|c|\), such that
\[
\Omega_0=\bar\omega,\qquad \mathsf P\Omega_c=\bar\omega,\qquad
\|\Omega_c-\bar\omega\|_{L^2(\mathbb T^2)} \le C|c|,
\]
and
\[
\omega_c(t,x,y):=\Omega_c(x,y-ct)
\]
is a global smooth solution of \eqref{eq:euler}.

\item[\textup{(ii)}]
If \(a,b>0\), there exist global smooth traveling-wave solutions \(\omega_n\) of
\eqref{eq:euler}, with mean-zero initial data \(\omega_{0,n}:=\omega_n(0,\cdot)\), and times \(T_n\to\infty\) such that
\begin{equation}\label{eq:initialL2}
\|\omega_{0,n}-\bar\omega\|_{L^2(\mathbb T^2)} \rightarrow0,
\end{equation}
while
\begin{equation}\label{eq:escapeL2}
\|\omega_n(T_n)-\bar\omega\|_{L^2(\mathbb T^2)} \ge\sqrt2\min\{a,b\}.
\end{equation}
Moreover,
\[
\sup_{t\in\mathbb R} \operatorname{dist}_2(\omega_n(t),\mathcal O_{a,b})
\rightarrow0.
\]
Thus \(\bar\omega\) is Lyapunov unstable as an individual steady state in \(L^2(\mathbb T^2)\), within the class of smooth solutions with zero spatial mean velocity.
\end{enumerate}
\end{theorem}

\begin{remark}\label{rem:shear-individual}
Theorem~\ref{thm:instability} does not address the individual stability of shear states. For $\bar\omega=a\cos x$, $a>0$, Theorem~\ref{thm:stability} controls the distance to $\mathcal O_{a,0}$, but does not control the translation in the $x$ direction. The traveling waves in Theorem~\ref{thm:instability}\textup{(i)} translate in the $y$ direction and satisfy
\[
\|\Omega_c(x,y-ct)-a\cos x\|_{L^2(\mathbb T^2)} =
\|\Omega_c-a\cos x\|_{L^2(\mathbb T^2)}, \qquad t\in\mathbb R,
\]
since the shear state is independent of $y$. Consequently, any sequence of these traveling waves whose initial data converge to $a\cos x$ remains uniformly close
to this fixed state for all time. This excludes the present traveling-wave mechanism for the shear state, without determining its stability under general
perturbations. The individual $L^2$ stability or instability of shear states within the zero-mean-velocity class is left unresolved by our analysis.
\end{remark}

\begin{remark}
For the traveling waves constructed in Theorem~\ref{thm:instability}\textup{(i)}, the unique minimizing translation attaining the orbital distance is $\boldsymbol\theta_c(t)=(0,ct)\in\mathbb T^2$, with $\left|\frac{\dd\boldsymbol\theta_c(t)}{\dd t}\right| =|c|$.
Writing \(z_c:=\Omega_c-\bar\omega\), we have
\[
\begin{aligned}
\operatorname{dist}_2
\bigl(\omega_c(t),\mathcal O_{a,b}\bigr)
=\bigl\|\omega_c(t)
-\bar\omega(\cdot-\boldsymbol\theta_c(t))\bigr\|_{L^2(\mathbb T^2)}
=\|z_c\|_{L^2(\mathbb T^2)}.
\end{aligned}
\]
Moreover, there exist constants \(C_1,C_2>0\), independent of \(c\) and \(t\), such that
\[
C_1\operatorname{dist}_2 \bigl(\omega_c(t),\mathcal O_{a,b}\bigr)
\le \left|\frac{\dd\boldsymbol\theta_c(t)}{\dd t}\right|
\le C_2\operatorname{dist}_2 \bigl(\omega_c(t),\mathcal O_{a,b}\bigr)
\]
for all \(t\in\mathbb R\) and sufficiently small \(c\ne0\); see Corollary~\ref{inst:phase-speed}.

In their study of vorticity gradient growth, Jeong, Yao, and Zhou
\cite[Proposition~2.1]{JeongYaoZhou} construct $C^1$ translation parameters for sufficiently small smooth perturbations of these steady states, with uniformly small upper bounds on both the translation speed and the associated $L^2$ error for $t\ge0$. For the exact traveling waves constructed here, we identify
the unique minimizing translation and obtain a two-sided comparison between its speed and the orbital distance.
\end{remark}

\begin{remark}
The individual instability in Theorem~\ref{thm:instability}\textup{(ii)} also holds in $H^s(\mathbb T^2)$ for every fixed $s\ge0$. Indeed, for $a>b>0$ and each integer $m\ge3$, the smoothness and invertibility properties used in Proposition~\ref{inst:profiles} remain valid in $H^m$. The implicit function theorem therefore gives an $H^m$ branch, which agrees with the original $H^3$
branch by local uniqueness of the augmented system. Consequently,
\begin{equation}\label{eq:Omega-estimate}
\|\Omega_c-\bar\omega\|_{H^m(\mathbb T^2)} \le C_m|c|
\end{equation}
for sufficiently small $|c|$. Taking an integer $m\ge\max\{3,s\}$ and choosing the speeds sufficiently small at each stage of the approximation argument, we obtain
\[
\|\omega_{0,n}-\bar\omega\|_{H^s(\mathbb T^2)} \rightarrow0,
\]
while retaining \eqref{eq:escapeL2}. The same positive escape bound therefore proves $H^s$ instability.
\end{remark}

\subsection{Proof strategy}

Building on the works of Elgindi \cite{Elgindi} and Wang, Wang and Zhu \cite{WWZ}, we exploit the spectral energy--enstrophy estimate and the conserved vorticity distribution to control perturbations of first Laplacian eigenstates $\mathbf E_1$. While the conservation of kinetic energy and the vorticity distribution yields linear estimates at nondegenerate states, it leads to square-root estimates at shear and equal-amplitude cellular states, owing to the degeneracy of the corresponding amplitude constraints. Our main goal is to overcome this loss by exploiting the full information contained in the vorticity distribution.
To overcome this degeneracy, we exploit the full information contained in the vorticity distribution. Let \(Q_f\) denote the increasing rearrangement of \(f\),
and define
\[
\boldsymbol d(f,g)=
\left(\int_0^1 |Q_f(\eta)-Q_g(\eta)|^2\,\dd\eta\right)^{1/2}.
\]
This is the quadratic Wasserstein distance between the value distributions of \(f\) and \(g\); see Section~\ref{sec:rearrangements}. Since \(\omega_t\in\mathcal R_{\omega_0}\), the contraction property of rearrangements and the spectral estimate imply
\[
\begin{aligned}
\boldsymbol d(\mathsf P\omega_t,\bar\omega)
\le \boldsymbol d(\mathsf P\omega_t,\omega_t)
+\boldsymbol d(\omega_0,\bar\omega)
\le C\varepsilon, \qquad t\in\mathbb R,
\end{aligned}
\]
where $\mathsf P$ denotes the $L^2$ orthogonal projection onto $\mathbf E_1$. Thus, it remains to derive sharper lower bounds for \(\boldsymbol d\) along suitable one-parameter families in the first eigenspace.

\begin{itemize}
\item[(i)]  For shear states, assume $a>0$ and $b=0$, and take $f=\bar\omega+s\cos y$, where $s>0$ is sufficiently small. Since $Q_{\bar\omega}\le a$, equimeasurability gives
\[
\boldsymbol d(f,\bar\omega)^2 \ge\int_{\mathbb T^2}(f-a)_+^2\,\dd\mu \ge Cs^{5/2}.
\]
Here and below, $C$ denotes a positive constant that may vary from line to line. The last estimate follows from an excess of size $s$ on a region of measure of order $s^{1/2}$. 

\item [(ii)] For equal-amplitude states, the maximum-value argument is no longer effective. Instead, we exploit the splitting of the saddle value at zero. Let $f=\bar\omega+s(\cos x-\cos y)$, where $s>0$ is sufficiently small. We introduce the localized test function $\phi_s(\xi)=(s-|\xi|)_+$. A comparison of the two distributions near the saddle value yields
\[
\int_{\mathbb T^2} [\phi_s(\bar\omega)-\phi_s(f)]\,\dd\mu \ge cs^2.
\]
On the other hand, the localized Lipschitz estimate for \(\phi_s\), together with $\mu\{|\bar\omega|\le2s\} \le Cs\log(1/s)$, gives
\[
\begin{aligned} 
cs^2 \le \int_{\mathbb T^2}
[\phi_s(\bar\omega)-\phi_s(f)]\,\dd\mu \le
C\boldsymbol d(f,\bar\omega)\sqrt{s\log(1/s)} +\frac{\boldsymbol d(f,\bar\omega)^2}{s}.
\end{aligned}
\]
It follows that $\boldsymbol d(f,\bar\omega) \ge {C s^{3/2}}/{\sqrt{\log(1/s)}}$.
\end{itemize}
Combining these lower bounds with the uniform \(O(\varepsilon)\) control of the rearrangement distance gives the improved stability estimates in Theorem~\ref{thm:stability}.

For sharpness under the conservation laws in Theorem~\ref{thm:sharpness}, we construct equimeasurable states with matching invariants but different distance scales, as in the disk construction of \cite{WangWangRadial}. We establish two-sided estimates for the rearrangement distances of the profiles \(V_s\) defined in \eqref{sharp:profiles}. In particular,
\[
\boldsymbol d(V_s,\bar\omega)=o(s), \qquad
cs\le \operatorname{dist}_2(V_s,\mathcal O_{a,b})\le Cs.
\]

To construct admissible smooth pairs, we first use an optimal rearrangement map to realize the Wasserstein distance exactly. We then regularize the resulting equimeasurable functions through a common smooth odd composition, preserving zero mean and both distance scales. The regularization is chosen sufficiently small to retain a strict ordering of the quadratic defect \(D(f)=\|f\|_2^2-2E(f)\). Finally, an area-preserving shear is used to adjust the defect and match the kinetic energies. The resulting smooth functions \(f_s,g_s\) satisfy
\[
g_s\in\mathcal R_{f_s},\qquad E(g_s)=E(f_s),
\]
and
\[
\begin{aligned}
c\boldsymbol d(V_s,\bar\omega)
\le \|f_s-\bar\omega\|_2
\le C\boldsymbol d(V_s,\bar\omega),\qquad
cs\le\operatorname{dist}_2(g_s,\mathcal O_{a,b})
\le Cs.
\end{aligned}
\]
Eliminating \(s\) establishes the optimality of the stability moduli under the stated conservation constraints.

Finally, we establish the individual \(L^2\) instability of first eigenstates with two nonzero amplitudes by constructing exact traveling waves. For \(\bar\omega=a\cos x+b\cos y\), \(a>b>0\), we seek solutions of the form
\[
\omega_c(t,x,y)=\Omega_c(x,y-ct), \qquad \Omega_c=\bar\omega+z_c,
\qquad \mathsf Pz_c=0.
\]
The corresponding profile equation is
\[
\nabla^\perp(\mathsf G\Omega_c+cx)
\cdot\nabla\Omega_c=0.
\]
The main difficulties are the nonperiodic term $cx$ in the moving-frame stream function and the nontrivial kernel of $\mathsf I-\mathsf G$. We construct a periodic replacement for $x$ and introduce auxiliary correction terms to satisfy the solvability conditions on the kernel, while preserving the profile
equation. The resulting reduced system on the kernel and its orthogonal complement has an invertible linearization, so the implicit function theorem yields the desired profiles.

Once such traveling waves have been constructed, Fourier orthogonality yields
\[
\begin{aligned}
\operatorname{dist}_2(\omega_c(t),\mathcal O_{a,b})
&=\|z_c\|_{L^2(\mathbb T^2)},\\
\|\omega_c(t)-\bar\omega\|_{L^2(\mathbb T^2)}^2
&=\|z_c\|_{L^2(\mathbb T^2)}^2 +2b^2\sin^2(ct/2).
\end{aligned}
\]
Thus, as $c\to0$, the initial data converge to $\bar\omega$ and the solutions remain uniformly close to its translation orbit, whereas $\|\omega_c(\pi/|c|)-\bar\omega\|_{L^2(\mathbb T^2)} \ge\sqrt{2}\,b$ for $c\ne0$. This proves individual $L^2$ instability. The case $a=b>0$ follows by approximation with unequal-amplitude states.

\subsection{Organization of the paper}

Section~\ref{sec:prelim} collects the spectral and amplitude estimates and introduces the rearrangement distance. Section~\ref{sec:stability} establishes lower bounds for this distance and proves Theorem~\ref{thm:stability}. Section~\ref{sec:sharpness} derives matching upper bounds and constructs smooth equimeasurable states with equal kinetic energy, proving Theorem~\ref{thm:sharpness}. 
Finally, Section~\ref{sec:instability} constructs exact traveling waves,
proves the individual instability asserted in Theorem~\ref{thm:instability}.

\section{Preliminary estimates}\label{sec:prelim}
\subsection{Spectral control and amplitude localization}
Let $\mathring L^2$ be the mean-zero subspace of $L^2(\mathbb T^2)$. Define
\begin{equation}\label{eq:defect}
 D(f):=\|f\|_{L^2(\mathbb T^2)}^2-2E(f)=\langle f,(\mathsf I-\mathsf G)f\rangle,
 \qquad f\in\mathring L^2.
\end{equation}
The first two distinct positive eigenvalues of $-\Delta$ are 1 and 2. The conservation of energy and enstrophy implies that
\[
D(\omega_t)=D(\omega_0),\qquad \forall\,t\in\mathbb R.
\]
We record the following properties of $D$.

\begin{lemma}\label{lem:defect-properties}
For all $f,g\in\mathring L^2$, the following hold:
\begin{enumerate}
\item[(i)]
$0\le D(f)\le\|f\|_{L^2(\mathbb T^2)}^2$, with $D(f)=0$ if and only if
$f\in\mathbf E_1$;

\item[(ii)]
$D(f+\omega)=D(f)$ for every $\omega \in\mathbf E_1$;

\item[(iii)]
$\sqrt{D(f+g)}\le\sqrt{D(f)}+\sqrt{D(g)}$.
\end{enumerate}
In particular,
\begin{equation}\label{eq:defect-lipschitz}
    \bigl|\sqrt{D(f)}-\sqrt{D(g)}\bigr|
    \le\sqrt{D(f-g)}\le\|f-g\|_{L^2(\mathbb T^2)}.
\end{equation}
\end{lemma}

\begin{proof}
Since $\mathsf Gf$ has zero mean, the Poincar\'e inequality and integration by parts give
\[
\|\mathsf Gf\|_{L^2(\mathbb T^2)}^2 \le\|\nabla\mathsf Gf\|_{L^2(\mathbb T^2)}^2 =\langle f,\mathsf Gf\rangle \le\|f\|_{L^2(\mathbb T^2)}\|\mathsf Gf\|_{L^2(\mathbb T^2)}.
\]
It follows that $\|\mathsf Gf\|_{L^2(\mathbb T^2)}\le\|f\|_{L^2(\mathbb T^2)}$ and
\[
0\le\langle f,\mathsf Gf\rangle\le\|f\|_{L^2(\mathbb T^2)}^2,
\]
which proves $0\le D(f)\le\|f\|_{L^2(\mathbb T^2)}^2$.
If $f\in\mathbf E_1$, then $\mathsf Gf=f$, so $D(f)=0$. Conversely, if $D(f)=0$, then $\langle f,\mathsf Gf\rangle=\|f\|_{L^2(\mathbb T^2)}^2$, and hence
\[
\begin{aligned}
0\le\|f-\mathsf Gf\|_{L^2(\mathbb T^2)}^2
=\|f\|_{L^2(\mathbb T^2)}^2+\|\mathsf Gf\|_{L^2(\mathbb T^2)}^2 -2\langle f,\mathsf Gf\rangle
=\|\mathsf Gf\|_{L^2(\mathbb T^2)}^2-\|f\|_{L^2(\mathbb T^2)}^2
\le0.
\end{aligned}
\]
Thus $f=\mathsf Gf$, which implies $-\Delta f=f$ and $f\in\mathbf E_1$. This proves \textup{(i)}.

For $\omega \in\mathbf E_1$, we have $(\mathsf I-\mathsf G)\omega =0$. By the self-adjointness of $\mathsf G$,
\[
\begin{aligned}
    D(f+\omega)
    =D(f)+2\langle f,(\mathsf I-\mathsf G)\omega \rangle
      +\langle \omega ,(\mathsf I-\mathsf G)\omega \rangle
    =D(f),
\end{aligned}
\]
which proves \textup{(ii)}.

To prove \textup{(iii)}, apply \textup{(i)} to $f+tg$:
\[
0\le D(f+tg)=D(f)+2t\langle f,(\mathsf I-\mathsf G)g\rangle+t^2D(g),  \qquad \forall \,t\in\mathbb R.
\]
If $D(g)>0$, this quadratic polynomial has nonpositive discriminant. If $D(g)=0$, its nonnegativity for every $t\in\mathbb R$ forces the coefficient of $t$ to vanish. In either case,
\[
\bigl|\langle f,(\mathsf I-\mathsf G)g\rangle\bigr| \le\sqrt{D(f)D(g)}.
\]
Therefore,
\[
\begin{aligned}
    D(f+g)
    &=D(f)+2\langle f,(\mathsf I-\mathsf G)g\rangle+D(g)\\
    &\le D(f)+2\sqrt{D(f)D(g)}+D(g)\\
    &=\bigl(\sqrt{D(f)}+\sqrt{D(g)}\bigr)^2,
\end{aligned}
\]
proving the triangle inequality. Applying this inequality to $f=(f-g)+g$ and $g=(g-f)+f$, and using $D(g-f)=D(f-g)$, gives \eqref{eq:defect-lipschitz}. The final bound in \eqref{eq:defect-lipschitz} follows from \textup{(i)}.
\end{proof}

Let $\bar\omega$ be given by \eqref{eq:reference}, with translation orbit $\mathcal O_{a,b}$ defined in \eqref{orb}. Let $\omega_t$ be the global Yudovich solution of \eqref{eq:euler} with mean-zero initial data $\omega_0\in L^\infty(\mathbb T^2)$. Let $\mathsf P$ denote the $L^2$ orthogonal projection onto $\mathbf E_1$, and write

\begin{equation}\label{AtBt}
    \mathsf P\omega_t(x,y)  =A_t\cos(x+\alpha_t)+B_t\cos(y+\beta_t),
\end{equation}
where $A_t,B_t\ge0$ and $\alpha_t,\beta_t\in\mathbb R$. Since $\omega\in C(\mathbb R;L^2(\mathbb T^2))$, the amplitudes $A_t$ and $B_t$ are continuous in $t$. They correspond to the $x$ and $y$ modes, respectively. By orthogonality,
\begin{equation}\label{eq:dist2}
    \operatorname{dist}_2
    (\mathsf P\omega_t,\mathcal O_{a,b})^2
    =\frac12\bigl((A_t-a)^2+(B_t-b)^2\bigr).
\end{equation}

The next two lemmas follow from the spectral and modified Casimir arguments in \cite{WWZ}. These arguments use only conservation of energy and the vorticity distribution, together with continuity in $L^2(\mathbb T^2)$, and therefore apply to Yudovich solutions.

\begin{lemma}[{\cite[Proposition~2.1]{WWZ}}] \label{lem:spectral}
Let $\bar\omega$ be given by \eqref{eq:reference}, and let $\omega_t$ be the global Yudovich solution of \eqref{eq:euler} with mean-zero initial data
$\omega_0\in L^\infty(\mathbb T^2)$. Then, for every $t\in\mathbb R$,
\begin{equation}\label{eq:spectralest}
\begin{aligned}
\operatorname{dist}_2 (\omega_t,\mathbf E_1)
\le \sqrt2 \operatorname{dist}_2(\omega_0,\mathbf E_1)
\le \sqrt2\|\omega_0-\bar\omega\|_{L^2(\mathbb T^2)},
\end{aligned}
\end{equation}
where $\operatorname{dist}_2 (\omega_t,\mathbf E_1)=\|\omega_t-\mathsf P\omega_t\|_{L^2(\mathbb T^2)}$.
\end{lemma}

The amplitude estimates below follow from Lemma~4.2 and the proof of Theorem~5.2 in \cite{WWZ}.

\begin{lemma}\label{lem:casimir}
Under the hypotheses of Lemma~\ref{lem:spectral}, let $A_t,B_t$ denote the amplitudes in \eqref{AtBt}. There exists a constant $C>0$, depending only on $a,b$, such that, for every sufficiently small $\varepsilon>0$,
\begin{equation}\label{eq:amplitudesymmetric}
\begin{gathered}
    \|\omega_0-\bar\omega\|_{L^2(\mathbb T^2)}\le\varepsilon
    \Longrightarrow\quad
    |A_t^2+B_t^2-a^2-b^2|+|A_t^2B_t^2-a^2b^2|\le C\varepsilon,
    \qquad \forall\,t\in\mathbb R.
\end{gathered}
\end{equation}
Moreover, under the same smallness assumption, the following estimates hold for every $t\in\mathbb R$:
\begin{enumerate}
\item[\textup{(i)}]
If $a>b>0$, then
\begin{equation}\label{eq:amplitudeunequal1}
    |A_t-a|+|B_t-b|\le C\varepsilon.
\end{equation}

\item[\textup{(ii)}]
If $a>0$ and $b=0$, then
\begin{equation}\label{eq:amplitudeunequal2}
    |A_t-a|\le C\varepsilon, \qquad |B_t|\le C\sqrt{\varepsilon}.
\end{equation}

\item[\textup{(iii)}]
If $a=b>0$, then
\begin{equation}\label{eq:amplitudeequal3}
    |A_t-a|+|B_t-a|\le C\sqrt{\varepsilon}.
\end{equation}
\end{enumerate}
The corresponding estimates for $a<b$ hold with $(a,A_t)$ and $(b,B_t)$ interchanged.
\end{lemma}

\subsection{Increasing rearrangements and Wasserstein distance}\label{sec:rearrangements}

To sharpen the $O(\sqrt{\varepsilon})$ bounds for $B_t$ in \eqref{eq:amplitudeunequal2} and for $|A_t-a|+|B_t-a|$ in \eqref{eq:amplitudeequal3}, we use conservation of the vorticity distribution. We first recall increasing rearrangements and introduce the associated $L^2$ distance between vorticity distributions.

For a real-valued function $f\in L^2(\mathbb T^2)$, define its distribution function by
\[
 F_f(\xi):=\mu\{f\le\xi\},  \qquad \xi\in\mathbb R.
\]
The increasing rearrangement of $f$ is the nondecreasing function $Q_f:(0,1)\to\mathbb R$ defined by
\begin{equation}\label{eq:increasing}
    Q_f(\eta) :=\inf\{\xi\in\mathbb R:F_f(\xi)\ge\eta\}, \qquad 0<\eta<1.
\end{equation}
The right-continuity of $F_f$ gives
\[
Q_f(\eta)\le\xi \quad\Longleftrightarrow\quad   \eta\le F_f(\xi).
\]
Consequently,
\[
 \bigl|\{\eta\in(0,1):Q_f(\eta)\le\xi\}\bigr|  =F_f(\xi),  \qquad \xi\in\mathbb R,
\]
where $|\cdot|$ denotes one-dimensional Lebesgue measure. Thus $Q_f$ and $f$ are equimeasurable, and in particular  $\|Q_f\|_{L^2(0,1)}=\|f\|_{L^2(\mathbb T^2)}$, where $Q_f\in L^2(0,1)$.

For $f,g\in L^2(\mathbb T^2)$, define
\begin{equation}\label{eq:distributiondistance}
\boldsymbol d(f,g)  :=   \left( \int_0^1 |Q_f(\eta)-Q_g(\eta)|^2\,\dd\eta \right)^{1/2}.
\end{equation}
This is the quadratic Wasserstein distance between the value distributions of $f$ and $g$; see \cite[Proposition~2.17 and Section~5.1]{Santambrogio}. We record the properties needed below.

\begin{lemma}\label{lem:rearrangements}
For all $f,g,h\in L^2(\mathbb T^2)$, the following hold:
\begin{enumerate}
\item[(i)]
$\boldsymbol{d}(f,g)=0$ if and only if $g\in\mathcal R_f$;
\item[(ii)]
$\boldsymbol{d}(f,h)\le \boldsymbol{d}(f,g)+\boldsymbol{d}(g,h)$;
\item[(iii)]
$\boldsymbol{d}(f,g)\le \|f-g\|_{L^2(\mathbb T^2)}$;
\item[(iv)]
If $F_f$ is continuous, then
\begin{equation}\label{eq:realizer}
Q_g(F_f(f))\in\mathcal R_g,
\qquad
\|f-Q_g(F_f(f))\|_2=\boldsymbol{d}(f,g),
\end{equation}
where $Q_g(0)=Q_g(1)=0$.
\end{enumerate}
\end{lemma}

\begin{proof}
If $g\in\mathcal R_f$, then $F_g=F_f$ and hence $Q_g=Q_f$, so $\boldsymbol d(f,g)=0$.
Conversely, if $\boldsymbol d(f,g)=0$, then $Q_f=Q_g$ almost everywhere on $(0,1)$.
Since $f$ and $g$ are equimeasurable with $Q_f$ and $Q_g$, respectively, it follows that $g\in\mathcal R_f$. This proves \textup{(i)}.
\textup{(ii)} is the triangle inequality in $L^2(0,1)$. Property \textup{(iii)} is the $L^2$ contraction inequality for rearrangements; see \cite[Lemma~2.7]{Burton1989}.

To prove \textup{(iv)}, note that the continuity of $F_f$ implies that the value distribution of $f$ is atomless. By \cite[Theorem~2.5]{Santambrogio}, the map $\xi\mapsto Q_g(F_f(\xi))$ transports the value distribution of $f$ to that of $g$.
Hence $Q_g(F_f(f))\in\mathcal R_g.$

Since $f,g\in L^2(\mathbb T^2)$, both value distributions have finite second moments. The above map is optimal for the quadratic cost by \cite[Theorem~2.9]{Santambrogio}.
Consequently, \cite[Proposition~2.17]{Santambrogio} gives
\[
\begin{aligned}
    \|f-Q_g(F_f(f))\|_2^2= \int_0^1 |Q_f(\eta)-Q_g(\eta)|^2\,\dd\eta=\boldsymbol d(f,g)^2.
\end{aligned}
\]
The endpoint values of $Q_g$ are irrelevant, since $\mu\{F_f(f)\in\{0,1\}\}=0$ by
\cite[Lemma~2.4]{Santambrogio}.
\end{proof}

Under the hypotheses of Lemma~\ref{lem:spectral}, the conservation of the vorticity distribution gives $\omega_t\in\mathcal R_{\omega_0}$. Hence Lemmas~\ref{lem:rearrangements} and
\ref{lem:spectral} yield
\begin{equation}\label{eq:dprojection}
\begin{aligned}
    \boldsymbol d(\mathsf P\omega_t,\bar\omega)
    &\le
    \boldsymbol d(\mathsf P\omega_t,\omega_t)
    +\boldsymbol d(\omega_0,\bar\omega)\\
    &\le
    \|(\mathsf I-\mathsf P)\omega_t\|_{L^2(\mathbb T^2)}
    +\|\omega_0-\bar\omega\|_{L^2(\mathbb T^2)}\\
    &\le
    \left(
        1+\sqrt2
    \right)
    \|\omega_0-\bar\omega\|_{L^2(\mathbb T^2)},
    \qquad t\in\mathbb R.
\end{aligned}
\end{equation}
Estimate \eqref{eq:dprojection} will be used to sharpen the amplitude bounds in the proof of Theorem~\ref{thm:stability}. The realization formula \eqref{eq:realizer} will be used to construct the equimeasurable functions in the proof of Theorem~\ref{thm:sharpness}.

\section{Improved quantitative orbital stability}\label{sec:stability}

In this section, we prove Theorem~\ref{thm:stability}. Let $\omega$ be the Yudovich solution in that theorem. By compactness of $\mathcal O_{a,b}$ and translation invariance of
\eqref{eq:euler}, a fixed spatial translation allows us to assume that
\[
\|\omega_0-\bar\omega\|_{L^2(\mathbb T^2)} =\operatorname{dist}_2(\omega_0,\mathcal O_{a,b}) \le\varepsilon
\]
for sufficiently small $\varepsilon>0$. Since $\mathcal O_{a,b}\subset\mathbf E_1$, orthogonality and \eqref{eq:dist2} give
\[
\begin{aligned}
    \operatorname{dist}_2(\omega_t,\mathcal O_{a,b})^2
= \|(\mathsf I-\mathsf P)\omega_t\|_{L^2(\mathbb T^2)}^2 +\frac12\bigl((A_t-a)^2+(B_t-b)^2\bigr).
\end{aligned}
\]
By \eqref{eq:spectralest}, the first term on the right is $O(\varepsilon^2)$ uniformly in time. When $a,b>0$ and $a\ne b$, Lemma~\ref{lem:casimir} already gives the required $O(\varepsilon)$ bound on the amplitude deviations.

It remains to consider the cases $ab=0$ and $a=b>0$. In each case, we derive a lower bound for $\boldsymbol d$ along a suitable one-parameter family in $\mathbf E_1$. Combining this lower bound with \eqref{eq:dprojection} and the amplitude estimates of Lemma~\ref{lem:casimir}, we obtain
\[
  B_t\le C\varepsilon^{4/5} \qquad\text{if } a>0,\ b=0,
\]
and
\[
|A_t-a|+|B_t-a| \le C\varepsilon^{2/3}  \bigl(\log(e/\varepsilon)\bigr)^{1/3} \qquad\text{if } a=b>0.
\]
Throughout this section, $C$ denotes a positive constant that may depend on $a,b$ and may change from line to line, but is independent of $t$, $\varepsilon$, and $s$.

\subsection{\texorpdfstring{The case $ab=0$}{The case ab=0}}

A rotation of the square torus through $\pi/2$ interchanges the two shear directions, so it suffices to consider $a>0$ and $b=0$. We first take $a=1$, so that $\bar\omega(x,y)=\cos x$, and recover the general case by scaling.

For $0\le s<1/4$, define
\begin{equation}\label{eq:stability-V}
    W_s(x,y):=\sqrt{1-s^2}\cos x+s\cos y.
\end{equation}
Then $W_0=\bar\omega$, and orthogonality gives $\|W_s\|_{L^2(\mathbb T^2)}^2=\|\bar\omega\|_{L^2(\mathbb T^2)}^2$. 
The next lemma estimates the contribution to the rearrangement distance from the region where $W_s$ exceeds $\max\bar\omega=1$.

\begin{lemma}\label{lem:stabilityshear}
There exists a constant $C>0$ such that
\begin{equation}\label{eq:stability-shear-lower}
\boldsymbol d(W_s,\bar\omega)\ge Cs^{5/4},
\qquad 0\le s<1/4.
\end{equation}
\end{lemma}

\begin{proof}
Since $Q_{\bar\omega}\le1$ and $Q_{W_s}$ is equimeasurable with $W_s$, we have
\[
\boldsymbol d(W_s,\bar\omega)^2 \ge \int_0^1 (Q_{W_s}(\eta)-1)_+^2\,\dd\eta= \int_{\mathbb T^2}(W_s-1)_+^2\,\dd\mu,
\]
where $r_+:=\max\{r,0\}$.

On the set $\bigl\{(x,y)\in[-\pi,\pi)^2:|x|\le\sqrt{s/2},\ \cos y\ge3/4\bigr\}$,
we have
\[
\begin{aligned}
W_s-1=\sqrt{1-s^2}(\cos x-1)-\frac{s^2}{1+\sqrt{1-s^2}}+s\cos y
\ge -\frac{x^2}{2}-s^2+\frac{3s}{4} \ge \frac{s}{4},
\end{aligned}
\]
and $\mu\bigl\{(x,y)\in[-\pi,\pi)^2:|x|\le\sqrt{s/2},\ \cos y\ge3/4\bigr\}\ge C\sqrt s$.
It follows that
\[
\begin{aligned}
    \boldsymbol d(W_s,\bar\omega)^2
\ge \frac{s^2}{16}\,  \mu\bigl\{|x|\le\sqrt{s/2},\ \cos y\ge3/4\bigr\}
    \ge C s^{5/2}.
\end{aligned}
\]
Taking square roots proves \eqref{eq:stability-shear-lower}.
\end{proof}

\begin{proof}[Proof of Theorem~\ref{thm:stability} in the case $ab=0$]

We first consider $(a,b)=(1,0)$. Fix $t\in\mathbb R$. By \eqref{eq:amplitudeunequal2} and \eqref{eq:amplitudesymmetric},
\begin{equation}\label{eq:stability-shear-amplitudes}
|A_t-1|+B_t^2\le C\varepsilon,
\qquad
|\sqrt{A_t^2+B_t^2}-1|=\frac{|A_t^2+B_t^2-1|}{\sqrt{A_t^2+B_t^2}+1}\le C\varepsilon.
\end{equation}
In particular, $1/2\le \sqrt{A_t^2+B_t^2}\le 2$ for sufficiently small $\varepsilon$. We can set
\[
s:=\frac{B_t}{\sqrt{A_t^2+B_t^2}}.
\]
Then $0\le s\le 2B_t\le C\sqrt{\varepsilon}<1/4$. Since $A_t\ge0$, we have $A_t/\sqrt{A_t^2+B_t^2}=\sqrt{1-s^2}$, and hence
\[
A_t\cos x+B_t\cos y=\sqrt{A_t^2+B_t^2}\, W_s.
\]

By \eqref{AtBt}, $\sqrt{A_t^2+B_t^2}\,W_s$ is a translate of $\mathsf P\omega_t$ and thus has the same value distribution. Since $\|W_s\|_{L^2(\mathbb T^2)}=\sqrt2/2$,
Lemma~\ref{lem:rearrangements} and \eqref{eq:dprojection} give
\begin{equation}\label{eq:stability-shear-distance}
\begin{aligned}
    \boldsymbol d(W_s,\bar\omega)
     &\le \boldsymbol d(W_s,\mathsf P\omega_t)
    +\boldsymbol d(\mathsf P\omega_t,\bar\omega)\\
    &= \boldsymbol d(W_s,\sqrt{A_t^2+B_t^2}\,W_s)
    +\boldsymbol d(\mathsf P\omega_t,\bar\omega)\\
    &\le
    \|W_s-\sqrt{A_t^2+B_t^2}\,W_s\|_{L^2(\mathbb T^2)}
    +\boldsymbol d(\mathsf P\omega_t,\bar\omega)\\
    &=\frac{|\sqrt{A_t^2+B_t^2}-1|}{\sqrt2}
      +\boldsymbol d(\mathsf P\omega_t,\bar\omega)
     \le C\varepsilon.
\end{aligned}
\end{equation}
Combining this upper bound with
Lemma~\ref{lem:stabilityshear}, we obtain
\[
    cs^{5/4}\le\boldsymbol d(W_s,\bar\omega)
    \le C\varepsilon.
\]
Consequently,
\begin{equation}\label{eq:stability-shear-parameter-bound}
 s\le C\varepsilon^{4/5}, \qquad B_t=\sqrt{A_t^2+B_t^2}\,s\le C\varepsilon^{4/5}.
\end{equation}

By \eqref{eq:dist2}, \eqref{eq:spectralest}, and the amplitude bounds \eqref{eq:stability-shear-amplitudes} and \eqref{eq:stability-shear-parameter-bound}, we obtain
\begin{equation}\label{eq:stability-shear-normalized}
\begin{aligned}
    \operatorname{dist}_2(\omega_t,\mathcal O_{1,0})
    \le \|(\mathsf I-\mathsf P)\omega_t\|_{L^2(\mathbb T^2)}
       +\frac{|A_t-1|+B_t}{\sqrt2}
    \le C\varepsilon^{4/5},
    \qquad t\in\mathbb R.
\end{aligned}
\end{equation}

For $a>0$ and $b=0$, apply \eqref{eq:stability-shear-normalized} to the rescaled Yudovich solution $\widetilde\omega_t:=a^{-1}\omega_{t/a}$, whose initial distance to $\mathcal O_{1,0}$ is at most $\varepsilon/a$. Since $\mathcal O_{a,0}=a\mathcal O_{1,0}$, we obtain
\[
\operatorname{dist}_2(\omega_t,\mathcal O_{a,0})
    =a\,\operatorname{dist}_2 (\widetilde\omega_{at},\mathcal O_{1,0})
    \le Ca^{1/5}\varepsilon^{4/5}, \qquad t\in\mathbb R,
\]
provided that $\varepsilon/a$ is sufficiently small.
\end{proof}

\subsection{\texorpdfstring{The case $a=b>0$}{The case a = b > 0}}

By the homogeneity of $\boldsymbol{d}$, it suffices to establish the rearrangement estimate for $a=b=1$, so that $\bar\omega(x,y)=\cos x+\cos y$. For $0<s<1/4$, define
\begin{equation}\label{eq:stability-K}
K_s(x,y):=\frac{(1+s)\cos x+(1-s)\cos y}{\sqrt{1+s^2}}.
\end{equation}
By orthogonality, $\|K_s\|_{L^2(\mathbb T^2)}=\|\bar\omega\|_{L^2(\mathbb T^2)}=1$.
Since $\|K_s\|_{L^\infty(\mathbb T^2)}=2/\sqrt{1+s^2}<2$, the set $\{|K_s|>2\}$ is empty, so the argument used in the shear case gives no lower bound. Instead, we use the splitting of the saddle value at zero. Indeed,
\[
\bar\omega(0,\pi)=\bar\omega(\pi,0)=0,
\qquad
K_s(0,\pi)=-K_s(\pi,0)=\frac{2s}{\sqrt{1+s^2}}>s.
\]
We therefore compare the two value distributions near zero using the test function
\[
\phi_s(\xi):=(s-|\xi|)_+,\qquad \xi\in\mathbb R.
\]
For all $\xi,\zeta\in\mathbb R$,
\begin{equation}\label{eq:stability-localized-lipschitz}
    |\phi_s(\xi)-\phi_s(\zeta)| \le
    |\xi-\zeta|\,\mathbf 1_{\{|\xi|\le2s\}}+\frac{|\xi-\zeta|^2}{s}.
\end{equation}
Indeed, if $|\xi|\le2s$, the estimate follows directly from the $1$-Lipschitz continuity of $\phi_s$.
If $|\xi|>2s$ and $|\xi-\zeta|\le s$, then $ |\zeta|\ge|\xi|-|\xi-\zeta|>s,$ so $\phi_s(\xi)=\phi_s(\zeta)=0$.
If $|\xi|>2s$ and $|\xi-\zeta|>s$, we obtain
\[
|\phi_s(\xi)-\phi_s(\zeta)|\le|\xi-\zeta|\le\frac{|\xi-\zeta|^2}{s}.
\]

\begin{lemma}\label{lem:stabilitycell}
There exist constants $C>0$ and $s_0\in(0,1/16]$ such that
\begin{equation}\label{eq:stability-cell-lower}
\boldsymbol{d}(K_s,\bar\omega)\ge C\frac{s^{3/2}}{\sqrt{\log(1/s)}}, \qquad 0<s<s_0.
\end{equation}
\end{lemma}

\begin{proof}
Set $V_s(x,y):=(1+s)\cos x+(1-s)\cos y$. By equimeasurability, \eqref{eq:stability-localized-lipschitz} and the Cauchy--Schwarz inequality,
\begin{equation}\label{eq:phi-difference-bound}
\begin{aligned}
\left|\int_{\mathbb T^2}[\phi_s(\bar\omega)-\phi_s(V_s)]\,\dd\mu\right|&=\left|\int_0^1\bigl[\phi_s(Q_{\bar\omega})-\phi_s(Q_{V_s})\bigr]\,\dd\eta\right|\\
&\le\int_0^1|Q_{\bar\omega}-Q_{V_s}|\mathbf{1}_{\{|Q_{\bar\omega}|\le 2s\}}\,\dd\eta
+\frac{\boldsymbol{d}(V_s,\bar\omega)^2}{s}\\
&\le\boldsymbol{d}(V_s,\bar\omega)\bigl(\mu\{|\bar\omega|\le 2s\}\bigr)^{1/2}
+\frac{\boldsymbol{d}(V_s,\bar\omega)^2}{s}.
\end{aligned}
\end{equation}
Then, we estimate the integral difference from below and the measure $\mu\{|\bar\omega|\le2s\}$ from above.

We first claim that
\begin{equation}\label{eq:stability-tent-gap}
    \int_{\mathbb T^2}
    \bigl[\phi_s(\bar\omega)-\phi_s(V_s)\bigr]\,\dd\mu
    \ge \frac{s^2}{16\pi}.
\end{equation}
Indeed, the torus endomorphism $(u,v)\mapsto(u+v,u-v)\pmod{2\pi}$ is a two-sheeted covering with constant Jacobian determinant $-2$. Hence, by the change-of-variables formula, for every $F\in L^1(\mathbb T^2)$,
\[
\int_{\mathbb T^2} F(x,y)\,\dd\mu(x,y)=\int_{\mathbb T^2} F(u+v,u-v)\,\dd\mu(u,v).
\]
The trigonometric addition formulas give
\[
\begin{aligned}
    \bar\omega(u+v,u-v)=2\cos u\cos v,\qquad  V_s(u+v,u-v)=2\bigl(\cos u\cos v-s\sin u\sin v\bigr).
\end{aligned}
\]
For each fixed $u$, the function $v\mapsto V_s(u+v,u-v)$ is a cosine with amplitude $2\sqrt{\cos^2 u+s^2\sin^2 u}$. Since the integral over a full period in $v$ is invariant under phase shifts and $\phi_s$ is even, we obtain
\[
\begin{aligned}
    \int_{\mathbb T^2} \phi_s(\bar\omega)-\phi_s(V_s)\dd\mu
    =\frac{1}{(2\pi)^2}\int_0^{2\pi}\int_0^{2\pi}
    \Bigl[
        \phi_s(2|\cos u|\cos v)
        -\phi_s\left(2\sqrt{\cos^2 u+s^2\sin^2 u}\cos v\right)
    \Bigr]\dd v\dd u.
\end{aligned}
\]
Since$\sqrt{\cos^2u+s^2\sin^2u}\ge|\cos u|$ and $\phi_s(\xi)=(s-|\xi|)_+$, the integrand on the right is nonnegative. We may restrict the integral to
\[
\bigl\{(u,v)\in[0,2\pi)^2: |\cos u|\le s/8,\ |\cos v|\ge 1/\sqrt2\bigr\}.
\]
On this set, we have
\[
\begin{aligned}
    2|\cos u\cos v| &\le s/4,\\
    2\sqrt{\cos^2 u+s^2\sin^2 u}\,|\cos v|
    &=2\sqrt{s^2+(1-s^2)\cos^2 u}\,|\cos v|
      \ge 2s|\cos v|\ge\sqrt2\,s.
\end{aligned}
\]
It follows from $\phi_s(\xi)=(s-|\xi|)_+$ that
\[
    \phi_s(2|\cos u|\cos v)\ge\frac{3s}{4},
    \qquad
    \phi_s\!\left(2\sqrt{\cos^2 u+s^2\sin^2 u}\,\cos v\right)=0.
\]
Thus the integrand is at least $3s/4$ throughout this set. Since
\[
    \bigl|\{u\in[0,2\pi):|\cos u|\le s/8\}\bigr|
    =4\arcsin(s/8),
    \qquad
    \bigl|\{v\in[0,2\pi):|\cos v|\ge1/\sqrt2\}\bigr|
    =\pi,
\]
we conclude that
\[
\begin{aligned}
\int_{\mathbb T^2}
\bigl[\phi_s(\bar\omega)-\phi_s(V_s)\bigr]\,\dd\mu  \ge \frac{3s}{4}\,
        \frac{4\arcsin(s/8)}{2\pi}\,
        \frac{\pi}{2\pi} \ge \frac{3s^2}{32\pi}  \ge \frac{s^2}{16\pi},
\end{aligned}
\]
where we used $\arcsin(s/8)\ge s/8$. This proves \eqref{eq:stability-tent-gap}.

We next claim that
\begin{equation}\label{eq:stability-small-band}
    \mu\{|\bar\omega|\le 2s\}
    \le Cs\log(1/s),
    \qquad 0<s<1/16.
\end{equation}
Indeed, in the coordinates above, $|\bar\omega|\le 2s$ is equivalent to $|\cos u\cos v|\le s$. For fixed $u$, let $r=|\cos u|$. The set of admissible $v\in[0,2\pi)$ has
length $2\pi$ if $r\le s$, and $4\arcsin(s/r)$ if $r>s$. Integrating in $v$ and then substituting $r=|\cos u|$ on each quarter-period in $u$, we obtain
\[
\begin{aligned}
    \mu\{|\bar\omega|\le 2s\}
    &=\frac{2}{\pi}\arcsin s
      +\frac{4}{\pi^2}\int_s^1
       \frac{\arcsin(s/r)}{\sqrt{1-r^2}}\,\dd r\\
    &\le \frac{2}{\pi}
       \left(\arcsin s
       +s\int_s^1\frac{\dd r}{r\sqrt{1-r^2}}\right)\\
    &=\frac{2}{\pi}
       \left(\arcsin s
       +s\log\frac{1+\sqrt{1-s^2}}{s}\right)
     \le Cs\log(1/s),
\end{aligned}
\]
where we used $\arcsin t\le\pi t/2$ for $0\le t\le1$. This proves \eqref{eq:stability-small-band}.

Combining \eqref{eq:phi-difference-bound}, \eqref{eq:stability-tent-gap}, and
\eqref{eq:stability-small-band}, we find
\begin{equation}\label{eq:stability-cell-delta}
    \frac{s^2}{16\pi}
    \le C\boldsymbol d(V_s,\bar\omega)\sqrt{s\log(1/s)}
       +\frac{\boldsymbol d(V_s,\bar\omega)^2}{s},
\end{equation}
which implies
\[
\boldsymbol{d}(V_s,\bar\omega) \ge C\frac{s^{3/2}}{\sqrt{\log(1/s)}},
\]
for some $C>0$ independent of $s$.

Finally, since $V_s=\sqrt{1+s^2}\,K_s$ and
$\|K_s\|_{L^2(\mathbb T^2)}=1$,
\[
    \|V_s-K_s\|_{L^2(\mathbb T^2)}
    =\sqrt{1+s^2}-1\le \frac{s^2}{2}.
\]
By parts \textup{(ii)} and \textup{(iii)} of Lemma~\ref{lem:rearrangements}, we obtain
\[
\begin{aligned}
    \boldsymbol d(K_s,\bar\omega)
    \ge \boldsymbol d(V_s,\bar\omega)
         -\|V_s-K_s\|_{L^2(\mathbb T^2)}
    \ge \frac{s^{3/2}}{\sqrt{\log(1/s)}}
       \left(C-\frac12\sqrt{s\log(1/s)}\right).
\end{aligned}
\]
Since $\sqrt{s\log(1/s)}\to0$ as $s\to0$, the factor in parentheses is at least $C/2$ for all sufficiently small $s>0$. This proves \eqref{eq:stability-cell-lower}.
\end{proof}

\begin{proof}[Proof of Theorem~\ref{thm:stability} in the case $a=b>0$]
We first take $a=b=1$, so that $\bar\omega=\cos x+\cos y$. Fix $t\in\mathbb R$.
By \eqref{eq:amplitudesymmetric} and \eqref{eq:amplitudeequal3},
\[
 |A_t^2+B_t^2-2|\le C\varepsilon, \qquad
|A_t-1|+|B_t-1|\le C\sqrt{\varepsilon}.
\]
For sufficiently small $\varepsilon$, we have $A_t+B_t\ge1$. Set
\[
s:=\frac{|A_t-B_t|}{A_t+B_t}.
\]
Then
\[
\left|\sqrt{\frac{A_t^2+B_t^2}{2}}-1\right|
=\frac{|A_t^2+B_t^2-2|}{2(\sqrt{({A_t^2+B_t^2})/{2}}+1)}
\le C\varepsilon, \qquad 0\le s\le C\sqrt{\varepsilon}<s_0,
\]
where $s_0$ is as in Lemma~\ref{lem:stabilitycell}.

With $K_0:=\bar\omega$, the coefficients of $\sqrt{({A_t^2+B_t^2})/{2}}\,K_s$ satisfy
\[
    \sqrt{\frac{A_t^2+B_t^2}{2}}\frac{1+s}{\sqrt{1+s^2}}=\max\{A_t,B_t\},
    \qquad
    \sqrt{\frac{A_t^2+B_t^2}{2}}\frac{1-s}{\sqrt{1+s^2}}=\min\{A_t,B_t\}.
\]
Thus, by \eqref{AtBt}, $\mathsf P\omega_t$ agrees with $\sqrt{({A_t^2+B_t^2})/{2}}\,K_s$ up to a translation and a possible interchange of $x$ and $y$. In particular, the two functions are equimeasurable. Since $\|K_s\|_{L^2(\mathbb T^2)}=1$, parts \textup{(ii)} and \textup{(iii)} of Lemma~\ref{lem:rearrangements}, together with \eqref{eq:dprojection}, give
\[
\begin{aligned}
    \boldsymbol d(K_s,\bar\omega)
    &\le \boldsymbol d(K_s,\sqrt{({A_t^2+B_t^2})/{2}}\,K_s)
         +\boldsymbol d(\sqrt{({A_t^2+B_t^2})/{2}}\,K_s,\bar\omega)\\
    &\le \|K_s-\sqrt{({A_t^2+B_t^2})/{2}}\,K_s\|_{L^2(\mathbb T^2)}
         +\boldsymbol d(\mathsf P\omega_t,\bar\omega)\\
    &\le |\sqrt{({A_t^2+B_t^2})/{2}}-1|+C\varepsilon\\
    &\le C\varepsilon.
\end{aligned}
\]
For $s>0$, Lemma~\ref{lem:stabilitycell} yields
\[
c\,\frac{s^{3/2}}{\sqrt{\log(1/s)}}
\le\boldsymbol d(K_s,\bar\omega)\le C\varepsilon
\quad\Longrightarrow\quad
s\le C\varepsilon^{2/3}  \bigl(\log(1/\varepsilon)\bigr)^{1/3}.
\]

To recover the amplitudes, observe that $\sqrt{({A_t^2+B_t^2})/{2}}$ lies between $A_t$ and $B_t$. Consequently,
\[
\begin{aligned}
    |A_t-1|+|B_t-1|
    &\le |A_t-B_t|+2|\sqrt{({A_t^2+B_t^2})/{2}}-1|\\
    &=(A_t+B_t)s+2|\sqrt{({A_t^2+B_t^2})/{2}}-1|\\
    &\le C\varepsilon^{2/3} \bigl(\log(e/\varepsilon)\bigr)^{1/3}.
\end{aligned}
\]
Combining this estimate with \eqref{eq:dist2} and \eqref{eq:spectralest}, we obtain
\begin{equation}\label{eq:stability-cell-normalized}
\begin{aligned}
\operatorname{dist}_2(\omega_t,\mathcal O_{1,1})
\le\|(\mathsf{I}-\mathsf{P})\omega_t\|_2+\operatorname{dist}_2(\mathsf{P}\omega_t,\mathcal O_{1,1})
\le C\varepsilon^{2/3}\bigl(\log(1/\varepsilon)\bigr)^{1/3},
\quad t\in\mathbb R.
\end{aligned}
\end{equation}

For general $a=b>0$, apply \eqref{eq:stability-cell-normalized} to the rescaled Yudovich solution $\widetilde\omega_t:=a^{-1}\omega_{t/a}$, whose initial distance to $\mathcal O_{1,1}$ is at most $\varepsilon/a$. Since $\mathcal O_{a,a}=a\mathcal O_{1,1}$, this gives
\[
\operatorname{dist}_2(\omega_t,\mathcal O_{a,a})=a\,\operatorname{dist}_2 (\widetilde\omega_{at},\mathcal O_{1,1})
    \le C a^{1/3}\varepsilon^{2/3}
    \bigl(\log(ea/\varepsilon)\bigr)^{1/3},
    \qquad t\in\mathbb R,
\]
provided that $\varepsilon/a$ is sufficiently small. For fixed $a>0$, this is the asserted estimate.
\end{proof}

\section{Optimality under the conservation laws}\label{sec:sharpness}

To prove Theorem~\ref{thm:sharpness}, we construct smooth, mean-zero, equimeasurable vorticities $f_s,g_s$ with $E(f_s)=E(g_s)$ such that
\[
\|f_s-\bar\omega\|_{L^2(\mathbb T^2)}=o(s),
\qquad
\operatorname{dist}_2(g_s,\mathcal O_{a,b})\ge cs.
\]
Precise estimates for $\|f_s-\bar\omega\|_{L^2(\mathbb T^2)}$ in terms of $s$ yield the optimality of $m_{a,b}$. For $0<s<1$, define
\begin{equation}\label{sharp:profiles}
V_s(x,y):=
\begin{cases}
\cos x+s\cos y,
& \bar\omega=\cos x,\\
(1+s)\cos x+(1-s)\cos y,
& \bar\omega=\cos x+\cos y.
\end{cases}
\end{equation}
By \eqref{eq:dist2},
\[
\operatorname{dist}_2(V_s,\mathcal O_{a,b})=
\begin{cases}
s/\sqrt2,&(a,b)=(1,0),\\
s,&(a,b)=(1,1).
\end{cases}
\]
The estimates below determine the precise order of $\boldsymbol d(V_s,\bar\omega)$ and show that it is $o(s)$. By \eqref{eq:realizer}, there exists a rearrangement of $V_s$ whose $L^2$ distance from $\bar\omega$ equals $\boldsymbol d(V_s,\bar\omega)$. We complete the construction by smooth approximation and by matching the energies via an area-preserving shear.

\subsection{Sharp estimates for the rearrangement distance}\label{sec:upper}

\subsubsection{The shear profile}

\begin{proposition}\label{sharp:shear}
Let $\bar\omega=\cos x$ and $V_s=\cos x+s\cos y$. There exist constants $c,C>0$ such that, for all sufficiently small $s>0$,
\begin{equation}\label{sharp:shear-bound}
 c s^{5/4}\le  \boldsymbol d(V_s,\bar\omega)  \le C s^{5/4}.
\end{equation}
\end{proposition}

\begin{proof}
For the lower bound, the profile $W_s$ in \eqref{eq:stability-V} satisfies
\[
\|V_s-W_s\|_{L^2(\mathbb T^2)} =\frac{1-\sqrt{1-s^2}}{\sqrt2} \le Cs^2.
\]
By Lemmas~\ref{lem:stabilityshear} and~\ref{lem:rearrangements},
\[
\begin{aligned}
\boldsymbol d(V_s,\bar\omega)
\ge \boldsymbol d(W_s,\bar\omega) -\|V_s-W_s\|_{L^2(\mathbb T^2)}
\ge Cs^{5/4}-Cs^2
\ge c s^{5/4}
\end{aligned}
\]
for sufficiently small $s>0$.

For the upper bound, we use the distribution functions $F_f$ and increasing rearrangements $Q_f$ defined in Section~\ref{sec:rearrangements}. Integrating first in $x$ gives
\[
F_{\bar\omega}(t)=1-\frac{\arccos t}{\pi}, \qquad -1<t<1,
\]
and
\[
F_{V_s}(t) =\frac1{2\pi}\int_0^{2\pi}  F_{\bar\omega}(t-s\cos y)\,\dd y,
\qquad t\in\mathbb R.
\]
By definition, $F_{\bar\omega}(t)=0$ for $t\le-1$ and $F_{\bar\omega}(t)=1$ for $t\ge1$. Since $|s\cos y|\le s$,
\[
F_{\bar\omega}(t-s)\le F_{V_s}(t)\le F_{\bar\omega}(t+s), \qquad t\in\mathbb R.
\]
Passing to the generalized inverses yields
\begin{equation}\label{sharp:shear-quantile-bound}
|Q_{V_s}(u)-Q_{\bar\omega}(u)|\le s, \qquad 0<u<1.
\end{equation}

Changing variables $u=F_{\bar\omega}(t)$ in \eqref{eq:distributiondistance}, we obtain
\[
\boldsymbol d(V_s,\bar\omega)^2 =\int_{-1}^1
  |Q_{V_s}(F_{\bar\omega}(t))-t|^2  F_{\bar\omega}'(t)\,\dd t.
\]
Here we used $Q_{\bar\omega}(F_{\bar\omega}(t))=t$ for $-1<t<1$. In particular,
\eqref{sharp:shear-quantile-bound} gives
\begin{equation}\label{Qt1}
|Q_{V_s}(F_{\bar\omega}(t))-t|\le s, \qquad -1<t<1.
\end{equation}
We now improve this estimate away from the endpoints.
Suppose that $r:=1-|t|\ge2s$. For $|z-t|\le s$, we have $1-|z|\ge r/2$, and hence
\[
|F_{\bar\omega}''(z)| =\frac{|z|}{\pi(1-z^2)^{3/2}} \le Cr^{-3/2}.
\]
Taylor's formula and $\int_0^{2\pi}\cos y\,\dd y=0$ give
\begin{equation}\label{sharp:shear-tail-difference}
\begin{aligned}
|F_{V_s}(t)-F_{\bar\omega}(t)|
\le\frac{s^2}{2\pi}\int_0^{2\pi}\cos^2y
\int_0^1(1-\theta)|F_{\bar\omega}''(t-\theta s\cos y)|\,\dd\theta\,\dd y
\le Cs^2r^{-3/2}.
\end{aligned}
\end{equation}

Let $p$ lie strictly between $t$ and $Q_{V_s}(F_{\bar\omega}(t))$, and set $z:=p-s\cos y$. Then
\[
|z-t|<2s\le r, \qquad |z|<1, \qquad 1-z^2\le2(1-|z|)\le2(r+2s)\le4r.
\]
Differentiating the averaging formula gives
\[
F_{V_s}'(p) =\frac1{2\pi}\int_0^{2\pi} \frac{\dd y}{\pi\sqrt{1-(p-s\cos y)^2}} 
\ge cr^{-1/2}.
\]
Since $F_{V_s}$ is continuous, $F_{V_s}(Q_{V_s}(u))=u$ for $0<u<1$. The mean value theorem and \eqref{sharp:shear-tail-difference} yield
\[
\begin{aligned}
cr^{-1/2}|Q_{V_s}(F_{\bar\omega}(t))-t|
\le |F_{V_s}(Q_{V_s}(F_{\bar\omega}(t)))-F_{V_s}(t)|
=|F_{\bar\omega}(t)-F_{V_s}(t)| \le Cs^2r^{-3/2}.
\end{aligned}
\]
Consequently,
\begin{equation}\label{Qt2}
   |Q_{V_s}(F_{\bar\omega}(t))-t| \le\frac{Cs^2}{r}, \qquad r=1-|t|\ge2s. 
\end{equation}

Finally, applying \eqref{Qt1} on $1-|t|<2s$ and \eqref{Qt2} on $1-|t|\ge2s$, together with
\[
F_{\bar\omega}'(t)\le C(1-|t|)^{-1/2}, \qquad -1<t<1,
\]
we obtain
\[
\begin{aligned}
\boldsymbol d(V_s,\bar\omega)^2 \le
Cs^2\int_0^{2s}r^{-1/2}\,\dd r +Cs^4\int_{2s}^1r^{-5/2}\,\dd r
\le Cs^{5/2}.
\end{aligned}
\]
Taking square roots proves the upper bound.
\end{proof}

\subsubsection{The cellular profile}

\begin{proposition}\label{sharp:cell}
Let $\bar\omega=\cos x+\cos y$ and $V_s=(1+s)\cos x+(1-s)\cos y$. There exist constants $c,C>0$ such that, for all sufficiently small $s>0$,
\begin{equation}\label{sharp:cell-bound}
 c\,\frac{s^{3/2}}{\sqrt{\log(1/s)}} \le \boldsymbol d(V_s,\bar\omega)
 \le C\,\frac{s^{3/2}}{\sqrt{\log(1/s)}}.
\end{equation}
\end{proposition}

\begin{proof}
For the lower bound, recall that $K_s=V_s/\sqrt{1+s^2}$ and
\[
\|V_s-K_s\|_{L^2(\mathbb T^2)}=\sqrt{1+s^2}-1\le\frac{s^2}{2}.
\]
By Lemmas~\ref{lem:stabilitycell} and~\ref{lem:rearrangements},
\[
\begin{aligned}
\boldsymbol d(V_s,\bar\omega)
\ge \boldsymbol d(K_s,\bar\omega)-\|V_s-K_s\|_{L^2(\mathbb T^2)}
\ge C\frac{s^{3/2}}{\sqrt{\log(1/s)}}-\frac{s^2}{2}
\ge \frac c2\frac{s^{3/2}}{\sqrt{\log(1/s)}}
\end{aligned}
\]
for sufficiently small $s>0$.

For the upper bound, we use the distribution functions $F_f$ and increasing rearrangements $Q_f$ defined in Section~\ref{sec:rearrangements}. By symmetry and the substitution $u=F_{\bar\omega}(t)$,
\begin{equation}\label{sharp:cell-distance-integral}
\boldsymbol d(V_s,\bar\omega)^2
= 2\int_0^2 \bigl|Q_{V_s}(F_{\bar\omega}(t))-t\bigr|^2 F_{\bar\omega}'(t)\,\dd t.
\end{equation}
To estimate \eqref{sharp:cell-distance-integral}, we derive upper bounds for $F_{\bar\omega}-F_{V_s}$ and $F_{\bar\omega}'$, together with a lower bound for $F_{V_s}'$.

Assume that $0<s<1/64$. We first derive integral representations for
$F_{V_s}$ and $F_{V_s}'$. The change of variables from Lemma~\ref{lem:stabilitycell} gives
\[
V_s(u+v,u-v)=2(\cos u\cos v-s\sin u\sin v).
\]
For each fixed $u$, this function has the same distribution in $v$ as
$2\sqrt{\cos^2u+s^2\sin^2u}\cos v$. Integrating in $v$ and using symmetry in $u$, we obtain
\begin{equation}\label{sharp:cell-tail}
1-F_{V_s}(2q)=\frac2{\pi^2}\int_0^{\pi/2}
\arccos\!\left(
\min\left\{
\frac{q}{\sqrt{\cos^2u+s^2\sin^2u}},1
\right\}\right)\,\dd u,
\qquad 0<q<1.
\end{equation}
The one-dimensional distributions are absolutely continuous. Averaging their densities yields
\begin{equation}\label{sharp:cell-derivative}
F_{V_s}'(2q) =\frac1{\pi^2}
\int_{\{u\in(0,\pi/2):\,\cos^2u+s^2\sin^2u>q^2\}} \frac{\dd u} {\sqrt{\cos^2u+s^2\sin^2u-q^2}}
\end{equation}
for almost every $q\in(0,1)$. The same formulas with $s=0$ hold for $\bar\omega$.
Both value distributions are symmetric about zero.

We first claim that
\begin{equation}\label{sharp:cell-difference}
0\le F_{\bar\omega}(t)-F_{V_s}(t) \le C\min\{s,s^2/t\}, \qquad 0<t<2.
\end{equation}
Indeed, the nonnegativity follows from $\sqrt{\cos^2u+s^2\sin^2u}\ge\cos u$ and the monotonicity of $\arccos$ in \eqref{sharp:cell-tail}. 

For $q\ge2s$, the fundamental theorem of calculus in the parameter $\sigma\in[0,s]$, Tonelli's theorem, and the substitution $r=\sqrt{\cos^2u+\sigma^2\sin^2u}$ give
\[
\begin{aligned}
F_{\bar\omega}(2q)-F_{V_s}(2q)
&=\frac{2q}{\pi^2}
\int_0^s\frac{\sigma}{1-\sigma^2}
\int_q^1
\frac{\sqrt{1-r^2}}
{r\sqrt{r^2-\sigma^2}\sqrt{r^2-q^2}}
\,\dd r\,\dd\sigma\\
&\le Cqs^2\int_q^1
\frac{\dd r}{r^2\sqrt{r^2-q^2}}\\
&=Cs^2\frac{\sqrt{1-q^2}}q
\le\frac{Cs^2}{q},
\end{aligned}
\]
where $\sigma\le s\le q/2\le r/2$. 

For $0<q<2s$, split \eqref{sharp:cell-tail} into $\cos u\le4s$ and $\cos u>4s$. The first region has length $\arcsin(4s)\le Cs$, so its contribution to the difference is at most $Cs$. On the second region,
\[
\frac{q}{\sqrt{\cos^2u+s^2\sin^2u}} \le\frac q{\cos u}<\frac12,
\qquad
0\le \frac1{\cos u} -\frac1{\sqrt{\cos^2u+s^2\sin^2u}} \le\frac{s^2\sin^2u}{2\cos^3u}.
\]
Thus the mean value theorem for $\arccos$ yields
\[
\begin{aligned}
F_{\bar\omega}(2q)-F_{V_s}(2q)
\le Cs+Cqs^2
\int_0^{\arccos(4s)}
\frac{\sin u}{\cos^3u}\,\dd u
\le Cs+Cq
\le Cs.
\end{aligned}
\]
Combining the estimates in the two cases and setting $t=2q$, we obtain \eqref{sharp:cell-difference}.

To convert \eqref{sharp:cell-difference} into an estimate for $Q_{V_s}(F_{\bar\omega}(t))-t$ and control the integral in \eqref{sharp:cell-distance-integral}, we claim that
\begin{equation}\label{sharp:cell-derivative-bounds}
F_{V_s}'(t)\ge c\log\frac e{s+t},  \qquad  F_{\bar\omega}'(t)\le C\log\frac et,\qquad \text{for almost every} \quad t\in(0,2).
\end{equation}
Indeed, restricting \eqref{sharp:cell-derivative} to $0<u<\arccos q$ and using
$\cos^2u+s^2\sin^2u\le1$, we obtain
\[
F_{V_s}'(2q) \ge\frac{\arccos q}{\pi^2\sqrt{1-q^2}} \ge\frac1{\pi^2}
\]
for almost every $q\in(0,1)$.
If $q+s\le1/8$, then on $\pi/3<u<\arccos(2(q+s))$,
\[
0<\cos^2u+s^2\sin^2u-q^2 \le\cos^2u+s^2 \le\frac54\cos^2u.
\]
Therefore, restricting \eqref{sharp:cell-derivative} to this interval gives
\[
\begin{aligned}
F_{V_s}'(2q)\ge c\int_{\pi/3}^{\arccos(2(q+s))}\frac{\dd u}{\cos u}
\ge c\int_{\pi/3}^{\arccos(2(q+s))}\tan u\,\dd u
=c\log\frac1{4(q+s)}
\ge c\log\frac e{q+s}.
\end{aligned}
\]
If $q+s>1/8$, the same bound follows from $F_{V_s}'(2q)\ge1/\pi^2$, since
$\log(e/(q+s))\le\log(8e)$. Setting $t=2q$ and using $q+s\le t+s$ proves the lower bound in \eqref{sharp:cell-derivative-bounds}.

For the upper bound, set $s=0$ in \eqref{sharp:cell-derivative} and substitute $\cos^2u=q^2+(1-q^2)r^2$ to obtain
\[
F_{\bar\omega}'(2q) =\frac1{\pi^2}\int_0^1 \frac{\dd r}
{\sqrt{1-r^2}\sqrt{q^2+(1-q^2)r^2}}, \qquad 0<q<1.
\]
For $0<q\le1/2$, splitting at $r=1/2$ yields
\[
\begin{aligned}
F_{\bar\omega}'(2q)\le C\int_0^{1/2}\frac{\dd r}{\sqrt{q^2+r^2}}
+C\int_{1/2}^1\frac{\dd r}{\sqrt{1-r^2}}  \le C\log\frac eq.
\end{aligned}
\]
For $1/2<q<1$, the same representation gives
\[
F_{\bar\omega}'(2q) \le\frac2{\pi^2}\int_0^1 \frac{\dd r}{\sqrt{1-r^2}} =\frac1\pi.
\]
Taking $t=2q$ proves the upper bound in \eqref{sharp:cell-derivative-bounds}.

Combining \eqref{sharp:cell-difference} with \eqref{sharp:cell-derivative-bounds}, we now show that
\begin{equation}\label{sharp:cell-quantile-displacement}
0\le Q_{V_s}(F_{\bar\omega}(t))-t\le\frac{C\min\{s,s^2/t\}}{\log(e/(s+t))},
\qquad 0<t<2.
\end{equation}
Indeed, the pointwise bound $|V_s-\bar\omega|\le2s$ and \eqref{sharp:cell-difference} give
\[
0\le Q_{V_s}(F_{\bar\omega}(t))-t\le2s.
\]
Since both distribution functions are continuous and strictly increasing on $[-2,2]$, every $p$ between $t$ and $Q_{V_s}(F_{\bar\omega}(t))$ satisfies $t\le p\le t+2s$ and $p<2$. Thus \eqref{sharp:cell-derivative-bounds} implies $F_{V_s}'(p)\ge c\log (e/({s+t}))$ almost everywhere on this interval, with $c>0$ independent of $s$ and $t$. Absolute continuity and the inverse relation yield
\[
\begin{aligned}
c\log\frac e{s+t}\,\bigl[Q_{V_s}(F_{\bar\omega}(t))-t\bigr]
\le \int_t^{Q_{V_s}(F_{\bar\omega}(t))} F_{V_s}'(p)\,\dd p
= F_{\bar\omega}(t)-F_{V_s}(t) \le C\min\{s,s^2/t\}.
\end{aligned}
\]
This proves \eqref{sharp:cell-quantile-displacement}.

We now return to \eqref{sharp:cell-distance-integral}. Using \eqref{sharp:cell-derivative-bounds}, \eqref{sharp:cell-quantile-displacement} and
\[
\log\frac e{s+t}\ge
\begin{cases}
\log(1/s),&0<t<s,\\
c\log(e/t),&s\le t<2,
\end{cases}
\]
we obtain
\[
\begin{aligned}
\boldsymbol d(V_s,\bar\omega)^2
\le\frac{Cs^2}{(\log(1/s))^2}\int_0^s\log\frac et\,\dd t +Cs^4\int_s^2\frac{\dd t}{t^2\log(e/t)}
\le C\frac{s^3}{\log(1/s)}.
\end{aligned}
\]
Here we used the elementary estimates
\[
\int_0^s\log\frac et\,\dd t
\le Cs\log\frac1s,
\qquad
\int_s^2\frac{\dd t}{t^2\log(e/t)}
\le\frac{C}{s\log(1/s)}
\]
for sufficiently small $s>0$. Taking square roots proves the upper bound.

\end{proof}

\subsection{Construction of smooth counterexamples} \label{sec:sharp-construction}

For the profiles in \eqref{sharp:profiles}, Propositions~\ref{sharp:shear} and~\ref{sharp:cell} give
\begin{equation}\label{sharp:delta-scale}
\boldsymbol d(V_s,\bar\omega)=o(s),
\qquad \text{as } \,s\downarrow0.
\end{equation}
We first choose a rearrangement of $V_s$ attaining this distance from $\bar\omega$, and then construct smooth equimeasurable approximations $f_s$ and $\widetilde V_s$ such that $D(\widetilde V_s)<D(f_s)$.

\begin{proposition}\label{sharp:smoothing}
There exist constants $c,C>0$ such that, for every sufficiently small $s>0$, there exist smooth mean-zero functions $f_s,\widetilde V_s$ on $\mathbb T^2$ satisfying $\widetilde V_s\in\mathcal R_{f_s}$ and
\begin{equation}\label{sharp:smoothing-distance}
c\boldsymbol d(V_s,\bar\omega)
\le \|f_s-\bar\omega\|_{L^2(\mathbb T^2)}
\le C\boldsymbol d(V_s,\bar\omega).
\end{equation}
\begin{equation}\label{sharp:smoothing-approximation}
\|\widetilde V_s-V_s\|_{L^2(\mathbb T^2)}
\le C\boldsymbol d(V_s,\bar\omega).
\end{equation}
\begin{equation}\label{sharp:smoothing-defect}
0\le D(\widetilde V_s)<D(f_s)
\le C\boldsymbol d(V_s,\bar\omega)^2.
\end{equation}
\end{proposition}

\begin{proof}
Each level set of $\bar\omega$ and $V_s$ has measure zero, as follows by integrating first in $x$. Since both profiles are continuous, $F_{\bar\omega}$ and $F_{V_s}$ are continuous and strictly increasing on the ranges of $\bar\omega$ and $V_s$, respectively. We interpret $Q_{V_s}\circ F_{\bar\omega}$ by its continuous extension to the endpoints of the range of $\bar\omega$.
By \eqref{eq:realizer},
\[
Q_{V_s}(F_{\bar\omega}(\bar\omega))\in\mathcal R_{V_s},
\qquad
\int_{\mathbb T^2}
Q_{V_s}(F_{\bar\omega}(\bar\omega))\,\dd\mu=0.
\]
Moreover, \eqref{eq:realizer}, $\bar\omega\in\mathbf E_1$, and Lemma~\ref{lem:defect-properties} give
\begin{equation}\label{sharp:realization-distance}
\bigl\|Q_{V_s}(F_{\bar\omega}(\bar\omega))-\bar\omega
\bigr\|_{L^2(\mathbb T^2)}
=\boldsymbol d(V_s,\bar\omega).
\end{equation}
\begin{equation}\label{sharp:realization-defect}
\begin{aligned}
0\le D\bigl(Q_{V_s}(F_{\bar\omega}(\bar\omega))\bigr)
=D\bigl(Q_{V_s}(F_{\bar\omega}(\bar\omega))
-\bar\omega\bigr)\le\boldsymbol d(V_s,\bar\omega)^2.
\end{aligned}
\end{equation}

We first show that
\begin{equation}\label{sharp:positive-defect}
D\bigl(Q_{V_s}(F_{\bar\omega}(\bar\omega))\bigr)>0.
\end{equation}
Otherwise, $Q_{V_s}(F_{\bar\omega}(\bar\omega))\in\mathbf E_1$. In the shear case, this function is independent of $y$ and even in $x$. In the cellular case, it is even in both variables and invariant under their interchange. Thus, it is a scalar multiple of \(\bar{\omega}\) in either case. Equimeasurability with $V_s$ would imply
\[
\frac{\|V_s\|_{L^\infty(\mathbb T^2)}}{\|\bar\omega\|_{L^\infty(\mathbb T^2)}}
=
\frac{\|V_s\|_{L^2(\mathbb T^2)}} {\|\bar\omega\|_{L^2(\mathbb T^2)}}.
\]
This gives $1+s=\sqrt{1+s^2}$ in the shear case and $1=\sqrt{1+s^2}$ in the cellular case, a contradiction.

We next construct smooth equimeasurable approximations. By the coarea formula and the implicit function theorem, $Q_{V_s}\circ F_{\bar\omega}$ is smooth whenever its argument is an interior regular value of $\bar\omega$ and its image is an interior regular value of $V_s$. The critical values of $V_s$, together with the images under $Q_{V_s}\circ F_{\bar\omega}$ of the critical values of $\bar\omega$, are
\[
\begin{cases}
\{-1-s,-1+s,1-s,1+s\},
&\bar\omega=\cos x,\\
\{-2,-2s,0,2s,2\},
&\bar\omega=\cos x+\cos y.
\end{cases}
\]
Here symmetry gives $Q_{V_s}(F_{\bar\omega}(0))=0$.

Choose a smooth odd function $\chi_s:\mathbb R\to\mathbb R$ such that $\chi_s(\xi)=b$ near each value $b$ listed above and
\begin{equation}\label{SUP}
 \sup_{\xi\in\mathbb R}|\chi_s(\xi)-\xi|
\le c\min\left\{
\boldsymbol d(V_s,\bar\omega),
\sqrt{D\bigl(Q_{V_s}(F_{\bar\omega}(\bar\omega))\bigr)}
\right\},   
\end{equation}
where $c>0$ is fixed and sufficiently small. Such a function is obtained by modifying the identity with smooth cutoffs in sufficiently small disjoint neighborhoods of these values, chosen symmetrically about zero.

The composition $\chi_s\circ Q_{V_s}\circ F_{\bar\omega}$ is locally constant near every possible nonsmooth point, including one-sided neighborhoods of the endpoints,
and smooth elsewhere. Therefore, it extends smoothly beyond the range of $\bar\omega$. Consequently,
\[
f_s:=\chi_s\bigl(Q_{V_s}(F_{\bar\omega}(\bar\omega))\bigr),
\qquad
\widetilde V_s:=\chi_s(V_s)
\]
are smooth. Since $Q_{V_s}(F_{\bar\omega}(\bar\omega))$ and $V_s$ are equimeasurable, so are $f_s$ and $\widetilde V_s$. Since $V_s(x+\pi,y+\pi)=-V_s(x,y)$ and $\chi_s$ is odd, $\widetilde V_s$ has zero mean. The equimeasurability then gives the same conclusion
for $f_s$.

The uniform approximation \eqref{SUP} gives
\begin{equation}\label{sharp:approximation-error}
\begin{aligned}
\max\left\{
\bigl\|f_s-Q_{V_s}(F_{\bar\omega}(\bar\omega)) \bigr\|_{L^2(\mathbb T^2)},
\|\widetilde V_s-V_s\|_{L^2(\mathbb T^2)} \right\}
\le c\min\left\{ \boldsymbol d(V_s,\bar\omega), \sqrt{D\bigl(Q_{V_s}(F_{\bar\omega}(\bar\omega))\bigr)} \right\}.
\end{aligned}
\end{equation}
Together with \eqref{sharp:realization-distance},
the reverse triangle inequality gives
\[
\begin{aligned}
\left|
\|f_s-\bar\omega\|_{L^2(\mathbb T^2)}
-\boldsymbol d(V_s,\bar\omega)
\right|
\le\bigl\|f_s-Q_{V_s}(F_{\bar\omega}(\bar\omega))\bigr\|_{L^2(\mathbb T^2)}
\le c\boldsymbol d(V_s,\bar\omega).
\end{aligned}
\]
Since $c$ is sufficiently small, this proves \eqref{sharp:smoothing-distance}.
Estimate \eqref{sharp:smoothing-approximation} follows directly from \eqref{sharp:approximation-error}.

Finally, $D(V_s)=0$ and \eqref{eq:defect-lipschitz} imply
\[
\begin{aligned}
\sqrt{D(\widetilde V_s)} \le c\sqrt{D\bigl(Q_{V_s}(F_{\bar\omega}(\bar\omega))\bigr)}
<(1-c)\sqrt{D\bigl(Q_{V_s}(F_{\bar\omega}(\bar\omega))\bigr)} \le\sqrt{D(f_s)}.
\end{aligned}
\]
Moreover, \eqref{eq:defect-lipschitz} and \eqref{sharp:realization-defect} yield
\[
\begin{aligned}
D(f_s) \le(1+c)^2 D\bigl(Q_{V_s}(F_{\bar\omega}(\bar\omega))\bigr) \le C\boldsymbol d(V_s,\bar\omega)^2.
\end{aligned}
\]
These inequalities prove \eqref{sharp:smoothing-defect}.
\end{proof}

We next match the energies by an area-preserving shear. Since equimeasurable functions have the same $L^2$ norm, it suffices to match their values of $D$. For $\tau\in\mathbb R$, define
\[
\Phi_\tau(x,y):=(x+\tau\sin y,y).
\]

\begin{lemma}\label{sharp:shear-adjustment}
There exist constants $c,C>0$ such that
\begin{equation}\label{sharp:shear-adjustment-bound}
\sqrt{D(V_s\circ\Phi_\tau)}\ge c\tau, \qquad \text{and}\qquad \|V_s\circ\Phi_\tau-V_s\|_{L^2(\mathbb T^2)}
\le C\tau,
\end{equation}
whenever $s>0$ and $\tau\ge0$ are sufficiently small.
\end{lemma}

\begin{proof}
Taylor's formula gives, uniformly for sufficiently small $s>0$,
\[
\|V_s\circ\Phi_\tau-V_s -\tau\sin y\,\partial_xV_s\|_{L^2(\mathbb T^2)} \le C\tau^2.
\]
For either profile in \eqref{sharp:profiles},
\[
-\Delta(\sin y\,\partial_xV_s) =2\sin y\,\partial_xV_s,
\]
and
\[
D(\sin y\,\partial_xV_s) =\frac12\|\sin y\,\partial_xV_s\|_{L^2(\mathbb T^2)}^2 \ge c,
\]
with $c$ independent of $s$. Since $V_s\in\mathbf E_1$, Lemma~\ref{lem:defect-properties} and
\eqref{eq:defect-lipschitz} yield
\[
\begin{aligned}
\sqrt{D(V_s\circ\Phi_\tau)} =\sqrt{D(V_s\circ\Phi_\tau-V_s)}
\ge\tau\sqrt{D(\sin y\,\partial_xV_s)}-C\tau^2
\ge c\tau-C\tau^2.
\end{aligned}
\]
For sufficiently small $\tau$, this proves the first estimate in \eqref{sharp:shear-adjustment-bound}.

The mean value theorem gives
\[
\|V_s\circ\Phi_\tau-V_s\|_{L^2(\mathbb T^2)} \le\tau\|\partial_xV_s\|_{L^\infty(\mathbb T^2)} \le C\tau,
\]
which proves the second estimate.
\end{proof}

\begin{proof}[Proof of Theorem~\ref{thm:sharpness}]
Let $f_s,\widetilde V_s$ be given by Proposition~\ref{sharp:smoothing}. Since $\Phi_\tau$ preserves area, \eqref{sharp:smoothing-approximation} gives
\[
\|\widetilde V_s\circ\Phi_\tau-V_s\circ\Phi_\tau \|_{L^2(\mathbb T^2)}
=\|\widetilde V_s-V_s\|_{L^2(\mathbb T^2)} \le C\boldsymbol d(V_s,\bar\omega).
\]
Choose a fixed $K>0$ sufficiently large. Since $\boldsymbol d(V_s,\bar\omega)\to0$ as $s\downarrow0$, Lemma~\ref{sharp:shear-adjustment}, \eqref{eq:defect-lipschitz}, and \eqref{sharp:smoothing-defect} imply that, for sufficiently
small $s>0$,
\[
\begin{aligned}
\sqrt{D\!\left(
\widetilde V_s\circ\Phi_{K\boldsymbol d(V_s,\bar\omega)}
\right)}
\ge (cK-C)\boldsymbol d(V_s,\bar\omega)>\sqrt{D(f_s)}.
\end{aligned}
\]
At $\tau=0$, \eqref{sharp:smoothing-defect} gives $D(\widetilde V_s)<D(f_s)$.
By continuity of $\tau\mapsto D(\widetilde V_s\circ\Phi_\tau)$, there exists $0<\tau_s<K\boldsymbol d(V_s,\bar\omega)$ such that $D(\widetilde V_s\circ\Phi_{\tau_s})=D(f_s)$. Define
\[
g_s:=\widetilde V_s\circ\Phi_{\tau_s}.
\]
Then $g_s$ is smooth, mean zero, and equimeasurable with $f_s$. Consequently,
\[
2E(g_s)=\|g_s\|_{L^2(\mathbb T^2)}^2-D(g_s)
=\|f_s\|_{L^2(\mathbb T^2)}^2-D(f_s)=2E(f_s).
\]

By \eqref{sharp:smoothing-approximation} and \eqref{sharp:shear-adjustment-bound},
\[
\begin{aligned}
\|g_s-V_s\|_{L^2(\mathbb T^2)}
\le\|\widetilde V_s-V_s\|_{L^2(\mathbb T^2)}+\|V_s\circ\Phi_{\tau_s}-V_s\|_{L^2(\mathbb T^2)}
\le C\boldsymbol d(V_s,\bar\omega)+C\tau_s
\le C\boldsymbol d(V_s,\bar\omega).
\end{aligned}
\]
Since $\boldsymbol d(V_s,\bar\omega)=o(s)$, \eqref{eq:dist2} and \eqref{sharp:profiles} yield
\[
\begin{aligned}
\operatorname{dist}_2(g_s,\mathcal O_{a,b})
&\ge\operatorname{dist}_2(V_s,\mathcal O_{a,b})-\|g_s-V_s\|_{L^2(\mathbb T^2)}\ge cs,\\
\|g_s-\bar\omega\|_{L^2(\mathbb T^2)}
&\le\|V_s-\bar\omega\|_{L^2(\mathbb T^2)}+\|g_s-V_s\|_{L^2(\mathbb T^2)}\le Cs.
\end{aligned}
\]

By \eqref{sharp:smoothing-distance}, we have
\[
c\boldsymbol d(V_s,\bar\omega)\le \|f_s-\bar\omega\|_{L^2(\mathbb T^2)}
\le C\boldsymbol d(V_s,\bar\omega).
\]
In the shear case, Proposition~\ref{sharp:shear} gives
\begin{equation}
cs\le m_{1,0}\!\left(\|f_s-\bar\omega\|_{L^2(\mathbb T^2)}\right)
=\|f_s-\bar\omega\|_{L^2(\mathbb T^2)}^{4/5}\le Cs.
\end{equation}
In the cellular case, Proposition~\ref{sharp:cell} yields
\[
c\frac{s^{3/2}}{\sqrt{\log(1/s)}}\le \|f_s-\bar\omega\|_{L^2(\mathbb T^2)}
\le C\frac{s^{3/2}}{\sqrt{\log(1/s)}}.
\]
For sufficiently small $s$, this implies
\[
s^2\le \|f_s-\bar\omega\|_{L^2(\mathbb T^2)}\le s,
\]
and hence
\[
\log\frac1s\le\log\frac{1}{\|f_s-\bar\omega\|_{L^2(\mathbb T^2)}}\le 2\log\frac1s.
\]
Thus,
\begin{equation}
cs\le m_{1,1}\!\left(\|f_s-\bar\omega\|_{L^2(\mathbb T^2)}\right)
=\|f_s-\bar\omega\|_{L^2(\mathbb T^2)}^{2/3}
\left( \log\frac{1}{\|f_s-\bar\omega\|_{L^2(\mathbb T^2)}} \right)^{1/3}\le Cs.
\end{equation}

In either case, the preceding estimates and the assumption $\widetilde m(r)/m_{a,b}(r)\to0$ as $r\downarrow0$ imply
\[
\widetilde m\!\left(\|f_s-\bar\omega\|_{L^2(\mathbb T^2)}\right)=o(s),
\qquad
\operatorname{dist}_2(g_s,\mathcal O_{a,b})\ge cs.
\]
Since both $f_s$ and $g_s$ converge to $\bar\omega$ in $L^2(\mathbb T^2)$, the neighborhood condition holds for any fixed $\delta>0$ when $s$ is sufficiently small. Hence, for any fixed $C>0$, the above estimates give
\[
\operatorname{dist}_2(g_s,\mathcal O_{a,b})>C\widetilde m\bigl(
\|f_s-\bar\omega\|_{L^2(\mathbb T^2)}\bigr)
\]
for all sufficiently small $s>0$. This proves the theorem.
\end{proof}

\section{Traveling waves and individual \texorpdfstring{$L^2$}{L2} instability}
\label{sec:instability}

We prove Theorem~\ref{thm:instability} by constructing exact traveling waves
\begin{equation}\label{eq:traveling-wave}
\omega_c(t,x,y)=\Omega_c(x,y-ct),
\end{equation}
with arbitrarily small nonzero speed $c$. We first construct profiles near $\bar\omega=a\cos x+b\cos y$ when $a>b>0$, and then extend the instability conclusion to $a=b>0$ by approximation. We write $\mathbf u_f:=\nabla^\perp\mathsf Gf$ for mean-zero $f$.

Substituting \eqref{eq:traveling-wave} into \eqref{eq:euler} yields the profile equation
\begin{equation}\label{profile}
(\mathbf u_{\Omega_c}-ce_y)\cdot\nabla\Omega_c
=\nabla^\perp(\mathsf G\Omega_c+cx)\cdot\nabla\Omega_c=0,
\qquad e_y=(0,1).
\end{equation}
A sufficient condition is that $\mathsf G\Omega_c+cx$ be locally a function of $\Omega_c$. However, the coordinate $x$ is not periodic. Hence we construct a periodic correction $q(\omega)$ and an auxiliary periodic function $h(\omega)$, both depending smoothly on $\omega$ near $\bar\omega$, such that
\begin{equation}\label{inst:qhderiv}
    \nabla^\perp q(\omega)\cdot\nabla\omega=-\partial_y\omega,
    \qquad
    \nabla^\perp h(\omega)\cdot\nabla\omega=0.
\end{equation}
The first identity allows us to replace $x$ by $q(\Omega_c)$ in \eqref{profile}, while the second allows us to add a multiple of $h(\Omega_c)$ without changing the transport term.
We use the coefficient of $h(\omega)$ and two further scalar parameters to satisfy the finite-dimensional solvability conditions. The implicit function theorem then yields the desired profiles.

\subsection{A smooth periodic coordinate correction}

Fix
\begin{equation}\label{inst:W}
 \bar\omega=a\cos x+b\cos y,\qquad a>b>0.
\end{equation}
Choose $0<d<a-b$.  For $|s|<d$, the level set $\{\bar\omega=s\}$ consists of the two disjoint graphs
\[
x=\pm\arccos\!\left(\frac{s-b\cos y}{a}\right).
\]
The corrections below use different functions of the vorticity on the two sides of $x=0$, while matching smoothly across the periodic boundary. Define
\[
\rho(s):=
\begin{cases}
\exp\!\left(-\dfrac{1}{1-(s/d)^2}\right),& |s|<d,\\
0,&|s|\ge d,
\end{cases}
\qquad
\chi(s):=\frac{\displaystyle\int_s^\infty\rho(\tau)\,\dd\tau}{\displaystyle\int_{-\infty}^\infty\rho(\tau)\,\dd\tau}.
\]
Then $\rho$ is smooth and even, $\chi(-s)=1-\chi(s)$, and
\[
\chi(s)=0\quad(s\ge d),\qquad \chi(s)=1\quad(s\le-d).
\]

For $\omega$ near $\bar\omega$, define
\begin{equation}\label{inst:qh}
 q(\omega)(x,y):=x-\pi\operatorname{sgn}(x)\chi(\omega(x,y)),
\quad h(\omega)(x,y):=\operatorname{sgn}(x)\rho(\omega(x,y)),\quad x\in [-\pi,\pi].
\end{equation}
The next lemma shows that $q(\omega)$ and $h(\omega)$ are periodic and depend smoothly on $\omega$, despite the appearance of $x$ and $\operatorname{sgn}(x)$.

\begin{lemma}\label{inst:smooth}
There is an open neighborhood $\mathcal U$ of $\bar\omega$ in $H^3(\mathbb T^2;\mathbb R)$ on which \eqref{inst:qh} defines smooth maps
\[
 q,h: \mathcal U \rightarrow H^3(\mathbb T^2;\mathbb R).
\]
Moreover, if $\omega\in\mathcal U\cap C^\infty(\mathbb T^2)$, then $q(\omega),h(\omega)\in C^\infty(\mathbb T^2)$. If $\omega\in\mathcal U$ is even in $y$, then so are $q(\omega)$ and $h(\omega)$.
\end{lemma}

\begin{proof}
Choose $r\in(0,\pi/4)$ such that $a\cos(2r)-b>d$. By the embedding $H^3(\mathbb T^2)\hookrightarrow C^1(\mathbb T^2)$, there is $\delta>0$ such that
\[
\|\omega-\bar\omega\|_{H^3(\mathbb T^2)}<\delta
\quad\Longrightarrow\quad
\|\omega-\bar\omega\|_{L^\infty(\mathbb T^2)}<a\cos(2r)-b-d.
\]
Fix the neighborhood
\[
\mathcal U:=
\left\{\omega\in H^3(\mathbb T^2;\mathbb R):
\|\omega-\bar\omega\|_{H^3(\mathbb T^2)}<\delta\right\}.
\]
Then every $\omega\in\mathcal U$ satisfies
\[
\begin{cases}
\omega(x,y)>d,& |x|<2r,\\
\omega(x,y)<-d,& \pi-2r<|x|\le\pi.
\end{cases}
\]
Consequently,
\[
q(\omega)(x,y)=
\begin{cases}
    x,& |x|<2r,\\
    x-\pi,& \pi-2r<x<\pi,\\
    x+\pi,& -\pi<x<-\pi+2r,
\end{cases}
\]
and $h(\omega)=0$ on these same neighborhoods. These formulas extend smoothly across $x=0$ and the identified endpoints $x=\pm\pi$. In particular, $q(\bar\omega),h(\bar\omega)\in C^\infty(\mathbb T^2)$.

Choose a fixed smooth $2\pi$-periodic function $\sigma$ such that
\[
\sigma(x)=\operatorname{sgn}(x)
\qquad\text{for }2r\le |x|\le\pi-2r.
\]
For $|x|<2r$ or $\pi-2r<|x|\le\pi$, we have
$\chi(\omega)-\chi(\bar\omega)=0$ and $\rho(\omega)=0$.
Hence, for every $\omega\in\mathcal U$, 
\begin{equation}\label{inst:qh-smooth-representation}
\begin{aligned}
    q(\omega)=q(\bar\omega)-\pi\sigma(x)\bigl[\chi(\omega)-\chi(\bar\omega)\bigr],
    \qquad
    h(\omega)&=\sigma(x)\rho(\omega).
\end{aligned}
\end{equation}
Since $\chi,\rho\in C^\infty(\mathbb R)$, the Sobolev composition theorem implies that the maps $\omega\mapsto\chi(\omega)$ and $\omega\mapsto\rho(\omega)$
are $C^\infty$ from $\mathcal U$ into $H^3(\mathbb T^2;\mathbb R)$. Multiplication by $\sigma$ is a bounded linear operator on $H^3(\mathbb T^2)$. Since $q(\bar\omega)\in C^\infty(\mathbb T^2)$, \eqref{inst:qh-smooth-representation} yields $q,h\in C^\infty\bigl(\mathcal U;H^3(\mathbb T^2;\mathbb R)\bigr).$ The same representation also shows that
\[
q(\omega),\,h(\omega)\in C^\infty(\mathbb T^2)
\qquad
\text{whenever}\,\,\omega\in\mathcal U\cap C^\infty(\mathbb T^2).
\]
Finally, if $\omega$ is even in $y$, then \eqref{inst:qh} directly implies that $q(\omega)$ and $h(\omega)$ are also even in $y$.
\end{proof}

For $\omega\in\mathcal U$, we now verify \eqref{inst:qhderiv}.  On $2r\le |x|\le\pi-2r$, they follow by differentiating \eqref{inst:qh} and using $\sigma=\operatorname{sgn}(x)$. Near $x=0,\pm\pi$, the preceding
proof gives $\nabla q(\omega)=e_x$ and $\nabla h(\omega)=0$, while
$\chi'(\omega)=\rho'(\omega)=0$. Hence, on the whole torus,
\begin{equation}\label{inst:qh-gradients}
\begin{aligned}
    \nabla q(\omega)=e_x-\pi\sigma(x)\chi'(\omega)\nabla\omega,\qquad
    \nabla h(\omega)=\sigma(x)\rho'(\omega)\nabla\omega,
    \qquad e_x=(1,0).
\end{aligned}
\end{equation}
All terms are continuous because $\omega\in H^3\hookrightarrow C^1$.
Rotating these identities and taking the scalar product with
$\nabla\omega$ yields \eqref{inst:qhderiv}.

\subsection{Construction of traveling-wave profiles}

Let
\[
\mathcal X:=
\left\{ 
\omega\in H^3(\mathbb T^2;\mathbb R):
\omega(x,-y)=\omega(x,y),\,
\int_{\mathbb T^2} \omega\,\dd\mu=0
\right\},
\qquad \mathcal K:=\operatorname{span}\{\cos x,\cos y,\sin x\}.
\]
Denote by $\mathsf{\Pi}$ the $L^2$ orthogonal projection onto $\mathcal K$. Since every element of $\mathcal X$ is orthogonal to $\sin y$,
\[
\mathsf\Pi\omega=\mathsf P\omega\quad \text{for}\,\,\omega\in\mathcal X,
\qquad
(\mathsf I-\mathsf\Pi)\mathcal X=\{z\in\mathcal X:\mathsf Pz=0\}.
\]
We seek profiles of the form
\[
\Omega_c=\bar\omega+z_c,
\qquad
z_c\in(\mathsf{I}-\mathsf{\Pi})\mathcal X,
\]
so that $\Omega_c$ has zero mean and $\mathsf{P}\Omega_c=\bar\omega$.

The identities \eqref{inst:qhderiv} allow us to add functions of $\omega$ and a multiple of $h(\omega)$ to $q(\omega)$ without changing its contribution to the profile equation \eqref{profile}. For $\nu=(\nu_1,\nu_2,\nu_3)\in \mathbb R^3$ and $\omega\in\mathcal U\cap\mathcal X$, define
\begin{equation}\label{inst:R}
\begin{aligned}
R(\omega,\nu):
={}&q(\omega)+\nu_1\omega+\nu_2\omega^3+\nu_3 h(\omega)-\int_{\mathbb T^2}
\bigl[q(\omega)+\nu_2\omega^3+\nu_3 h(\omega)\bigr]\,\dd\mu.
\end{aligned}
\end{equation}
Thus, $R(\omega,\nu)$ has zero mean and $R(\omega,\nu)\in\mathcal X$.
The three parameters will be used to satisfy the projection conditions on $\mathcal K$. Differentiating \eqref{inst:R} and using \eqref{inst:qhderiv}, we obtain
\begin{equation}\label{inst:Rderiv}
    \nabla^\perp R(\omega,\nu)\cdot\nabla \omega
    =-\partial_y \omega.
\end{equation}

Write $\Omega=\bar\omega+z$, with $z\in(\mathsf{I}-\mathsf{\Pi})\mathcal X$. It suffices to solve
\begin{equation}\label{inst:auxiliary}
    (\mathsf{I}-\mathsf{G})z=c R(\bar\omega+z,\nu).
\end{equation}
Indeed, since $\mathsf{G}\bar\omega=\bar\omega$,
\eqref{inst:auxiliary} and \eqref{inst:Rderiv} give
\[
\begin{aligned}
-\mathbf u_{\Omega}\cdot\nabla \Omega
=\nabla^\perp \bigl((\mathsf{I}-\mathsf{G})\Omega\bigr)\cdot\nabla \Omega
=\nabla^\perp \bigl((\mathsf{I}-\mathsf{G}) z \bigr)\cdot\nabla \Omega
=c\nabla^\perp {R}(\Omega,\nu)\cdot\nabla \Omega
=-c\,\partial_y \Omega,
\end{aligned}
\]
which is the equation \eqref{profile}.

For $c\ne0$, projecting \eqref{inst:auxiliary} onto $(\mathsf I-\mathsf\Pi)\mathcal X$ and $\mathcal K$ gives the equivalent system
\begin{equation}\label{inst:system}
\begin{cases}
(\mathsf{I}-\mathsf{G})z
-c(\mathsf{I}-\mathsf{\Pi})
  R(\bar\omega+z,\nu)=0,\\
\mathsf{\Pi} R(\bar\omega+z,\nu)=0.
\end{cases}
\end{equation}
Here we used $\mathsf{\Pi}(\mathsf{I}-\mathsf{G})z=0$ and divided the second projected equation by $c$. We retain the second equation at $c=0$ to obtain a smooth extension of the solvability condition.

We solve \eqref{inst:system} by the implicit function theorem.
Define
\begin{equation}\label{F}
\mathsf F(z,\nu,c)
:=
\begin{pmatrix}
(\mathsf I-\mathsf G)z
-c(\mathsf I-\mathsf\Pi)
  R(\bar\omega+z,\nu)\\
\mathsf\Pi R(\bar\omega+z,\nu)
\end{pmatrix}.
\end{equation}
By Lemma~\ref{inst:smooth} and the algebra property of $H^3(\mathbb T^2)$, the map
\[
\mathsf F:
(\mathsf I-\mathsf\Pi)\mathcal X
\times\mathbb R^3\times\mathbb R
\rightarrow
(\mathsf I-\mathsf\Pi)\mathcal X\times\mathcal K
\]
is smooth near the origin.

To apply the implicit function theorem, we must verify that $\mathsf F(0,0,0)=0$ and that $D_{(z,\nu)}\mathsf F(0,0,0)$ is an isomorphism.
The next two lemmas establish the compatibility condition at the origin and the invertibility of the derivative with respect to $\nu$ in the second component.

\begin{lemma}\label{inst:qorth}
For $\bar\omega$ defined in \eqref{inst:W}, $\mathsf{\Pi}q(\bar\omega)=0.$
\end{lemma}

\begin{proof}
Since $\bar\omega$ is even in $x$, the function $q(\bar\omega)$ is odd in $x$. Hence
\[
\int_{\mathbb T^2} q(\bar\omega)\,\dd\mu
=\int_{\mathbb T^2} q(\bar\omega)\cos x\,\dd\mu
=\int_{\mathbb T^2} q(\bar\omega)\cos y\,\dd\mu=0.
\]
To treat $\sin x$, note that
\[
\bar\omega(x+\pi,y+\pi)=-\bar\omega(x,y).
\]
For $-\pi<x<0$, the identity $\chi(-s)=1-\chi(s)$ gives
\[
\begin{aligned}
q(\bar\omega)(x+\pi,y+\pi)
=x+\pi-\pi\chi(-\bar\omega(x,y))
=x+\pi\chi(\bar\omega(x,y))
=q(\bar\omega)(x,y).
\end{aligned}
\]
By periodicity, the same identity holds on the whole torus. Translation invariance of $\mu$ yields
\[
\begin{aligned}
\int_{\mathbb T^2} q(\bar\omega)\sin x\,\dd\mu
=\int_{\mathbb T^2}
q(\bar\omega)(x+\pi,y+\pi)\sin(x+\pi)\,\dd\mu
=-\int_{\mathbb T^2} q(\bar\omega)\sin x\,\dd\mu.
\end{aligned}
\]
Thus $q(\bar\omega)$ is orthogonal to every element of $\mathcal K$.
\end{proof}

\begin{lemma}\label{inst:matrix}
The linear map
\[
\mathsf{M}:\mathbb R^3\rightarrow\mathcal K, \qquad 
\mathsf{M}\nu= 
\mathsf{\Pi}\bigl(  \nu_1\bar\omega +\nu_2\bar\omega^3 +\nu_3 h(\bar\omega) \bigr),
\]
is invertible.
\end{lemma}

\begin{proof}
The identities
\[
\cos^2 t=\frac{1+\cos2t}{2},  \qquad   \cos^3 t=\frac{3\cos t+\cos3t}{4}
\]
give
\[
\mathsf{\Pi}\bar\omega
=a\cos x+b\cos y,\qquad
\mathsf{\Pi}\bar\omega^3
=\frac34a(a^2+2b^2)\cos x
 +\frac34b(2a^2+b^2)\cos y.
\]
The function $h(\bar\omega)$ is odd in $x$. Since $\|\sin x\|_{L^2(\mathbb T^2)}^2=1/2$, we also have
\[
\begin{aligned}
\mathsf{\Pi}h(\bar\omega)
=2\left(
\int_{\mathbb T^2} \operatorname{sgn}(x)
          \rho(\bar\omega)\sin x\,\dd\mu
\right)\sin x
=2\left(
\int_{\mathbb T^2}|\sin x|\rho(\bar\omega)\,\dd\mu
\right)\sin x.
\end{aligned}
\]
Relative to the ordered basis $(\cos x,\cos y,\sin x)$ of $\mathcal K$, the matrix is
\begin{equation}\label{inst:M}
\mathsf{M} =
\begin{pmatrix}
a&\frac34a(a^2+2b^2)&0\\
b&\frac34b(2a^2+b^2)&0\\
0&0&2\displaystyle\int_{\mathbb T^2}
            |\sin x|\rho(\bar\omega)\,\dd\mu
\end{pmatrix}.
\end{equation}
Since $a>b>0$ and $\displaystyle\int_{\mathbb T^2} |\sin x|\rho(\bar\omega)\,\dd\mu>0$,
\[
\det\mathsf{M}=\frac32ab(a^2-b^2) \int_{\mathbb T^2}|\sin x|\rho(\bar\omega)\,\dd\mu >0.
\]
\end{proof}

Using the preceding lemmas, we now apply the implicit function theorem to \eqref{inst:system} to construct smooth traveling-wave profiles near $\bar\omega$.

\begin{proposition}\label{inst:profiles}
Let $\bar\omega$ be defined by \eqref{inst:W}. There exists a family of profiles $\Omega_c\in C^\infty(\mathbb T^2)\cap\mathcal U\cap\mathcal X$, defined for $|c|$ sufficiently small, such that
\[
\Omega_0=\bar\omega,
\qquad
\mathsf P\Omega_c=\bar\omega,
\]
and
\begin{equation}\label{inst:profile-equation}
(\mathbf u_{\Omega_c}-ce_y)\cdot\nabla\Omega_c=0.
\end{equation}
Moreover,
\begin{equation}\label{inst:profile-estimate}
\|\Omega_c-\bar\omega\|_{H^3(\mathbb T^2)}\le C|c|,
\end{equation}
where $C>0$ is independent of $c$.
\end{proposition}

\begin{proof}
Recall the smooth map $\mathsf F$ defined in \eqref{F}. Since $\mathsf\Pi$ annihilates constants, Lemma~\ref{inst:qorth} gives
\[
\mathsf F(0,0,0)=
\begin{pmatrix}
0\\
\mathsf\Pi q(\bar\omega)
\end{pmatrix}
=0.
\]
Differentiating with respect to $(z,\nu)$ at the origin, we obtain
\[
D_{(z,\nu)}\mathsf F(0,0,0)=
\begin{pmatrix}
\mathsf I-\mathsf G & 0\\
\mathsf\Pi D q(\bar\omega) & \mathsf M
\end{pmatrix},
\]
where $\mathsf M$ is the isomorphism in Lemma~\ref{inst:matrix}.

Every Fourier mode in $(\mathsf I-\mathsf\Pi)\mathcal X$ has $|k|^2\ge2$, and hence
\[
\frac12\le1-\frac1{|k|^2}<1.
\]
Thus $\mathsf I-\mathsf G$ is an isomorphism on that space, with
\begin{equation}\label{inst:inverse}
    \|(\mathsf I-\mathsf G)^{-1}f\|_{H^3(\mathbb T^2)}
    \le2\|f\|_{H^3(\mathbb T^2)},
    \qquad f\in(\mathsf I-\mathsf\Pi)\mathcal X.
\end{equation}
Lemma~\ref{inst:matrix} shows that the other diagonal block is an isomorphism as well. The lower-left block is bounded by Lemma~\ref{inst:smooth}, so this block triangular derivative is an isomorphism.

The implicit function theorem gives a smooth branch $c\mapsto(z_c,\nu_c)$ satisfying
\begin{equation}\label{inst:branch-estimate}
\mathsf F(z_c,\nu_c,c)=0,
\qquad (z_0,\nu_0)=(0,0),
\qquad \|z_c\|_{H^3(\mathbb T^2)}+|\nu_c|\le C|c|.
\end{equation}
For $|c|$ sufficiently small, $\Omega_c=\bar\omega+z_c\in\mathcal U\cap\mathcal X$ and $\mathsf P\Omega_c=\bar\omega$. The equations \eqref{inst:system} imply \eqref{inst:auxiliary}, or equivalently,
\begin{equation}\label{inst:profile-auxiliary}
    \Omega_c-\mathsf G\Omega_c=cR(\Omega_c,\nu_c).
\end{equation}
Therefore, the calculation following \eqref{inst:auxiliary} proves \eqref{inst:profile-equation},  while \eqref{inst:branch-estimate} yields \eqref{inst:profile-estimate}.

It remains to prove that $\Omega_c$ is smooth in space. Write $\nu_c=(\nu_1(c),\nu_2(c),\nu_3(c))$ and set
\[
A_c :=
1-c\bigl[
\nu_1(c)+3\nu_2(c)\Omega_c^2
-\pi\sigma\chi'(\Omega_c)
+\nu_3(c)\sigma\rho'(\Omega_c)
\bigr].
\]
The uniform $H^3$ bound on $\Omega_c$ and the boundedness of $\nu_c$ give
\[
\|A_c-1\|_{L^\infty(\mathbb T^2)}\le C|c|.
\]
For sufficiently small $|c|$, we have $A_c\ge1/2$. Differentiating \eqref{inst:profile-auxiliary} and using \eqref{inst:qh-gradients}, we obtain
\[
A_c\nabla\Omega_c =\nabla\mathsf G\Omega_c+ce_x.
\]
Fix such a $c$. If $\Omega_c\in H^m(\mathbb T^2)$ for an integer $m\ge3$, then
\[
A_c^{-1}\in H^m(\mathbb T^2), \qquad
\nabla\mathsf G\Omega_c\in H^{m+1}(\mathbb T^2),
\]
by the Sobolev composition theorem and elliptic regularity. The algebra property of $H^m(\mathbb T^2)$ gives $\nabla\Omega_c\in H^m(\mathbb T^2)$, and hence $\Omega_c\in H^{m+1}(\mathbb T^2)$. Starting from $m=3$ and iterating, we conclude that $\Omega_c\in C^\infty(\mathbb T^2)$.
\end{proof}

\begin{proof}[Proof of Theorem~\ref{thm:instability}\textup{(i)}]
Let $\Omega_c$ be given by Proposition~\ref{inst:profiles}, and define $\omega_c$ by \eqref{eq:traveling-wave}. Since $\mathsf G$ commutes with translations,
\eqref{inst:profile-equation} gives
\[
\partial_t\omega_c+\mathbf u_{\omega_c}\cdot\nabla\omega_c=
\bigl[(\mathbf u_{\Omega_c}-ce_y)\cdot\nabla\Omega_c\bigr] (x,y-ct)=0.
\]
Thus $\omega_c$ is a global smooth solution with mean-zero initial data and zero spatial mean velocity. The required estimate follows from \eqref{inst:profile-estimate}.
\end{proof}

We conclude with a matching lower bound for the profile perturbation constructed in Proposition~\ref{inst:profiles}.

\begin{corollary}\label{inst:phase-speed}
For the profiles $\Omega_c$ constructed in Proposition~\ref{inst:profiles}, there exist constants $C_1,C_2>0$, independent of $c$, such that
\begin{equation}\label{inst:profile-size-bound}
C_1|c| \le \|\Omega_c-\bar\omega\|_{L^2(\mathbb T^2)} \le C_2|c|
\end{equation}
for all sufficiently small $c\ne0$.
\end{corollary}

\begin{proof}
The upper bound follows from \eqref{inst:branch-estimate}. For the lower bound, write $z_c=\Omega_c-\bar\omega$. By \eqref{inst:auxiliary} and $\mathsf G\bar\omega=\bar\omega$,
\[
(\mathsf I-\mathsf G)z_c=cR(\Omega_c,\nu_c).
\]
By \eqref{inst:branch-estimate}, $\Omega_c\to\bar\omega$ in $H^3(\mathbb T^2)$ and
$\nu_c\to0$ as $c\to0$. Since $q(\bar\omega)$ is odd in $x$, it has zero mean. The definition and continuity of $R$ give
\[
R(\Omega_c,\nu_c)\rightarrow R(\bar\omega,0)=q(\bar\omega)
\quad\text{in }L^2(\mathbb T^2) \quad\text{as }c\to0.
\]
Moreover, $q(\bar\omega)(x,y)=x$ near $x=0$, so $q(\bar\omega)\not\equiv0$. Thus, for sufficiently small $|c|$,
\[
\|R(\Omega_c,\nu_c)\|_{L^2(\mathbb T^2)} \ge\frac12\|q(\bar\omega)\|_{L^2(\mathbb T^2)}>0.
\]

Since $\mathsf G$ has operator norm at most $1$ on the mean-zero subspace of $L^2(\mathbb T^2)$, we obtain
\[
\begin{aligned}
\|z_c\|_{L^2(\mathbb T^2)}
\ge\frac12 \|(\mathsf I-\mathsf G)z_c\|_{L^2(\mathbb T^2)}
=\frac{|c|}{2} \|R(\Omega_c,\nu_c)\|_{L^2(\mathbb T^2)}
\ge\frac{|c|}{4} \|q(\bar\omega)\|_{L^2(\mathbb T^2)}.
\end{aligned}
\]
This proves the lower bound in \eqref{inst:profile-size-bound}.
\end{proof}

\subsection{Proof of individual \texorpdfstring{$L^2$}{L2} instability}

\begin{proof}[Proof of Theorem~\ref{thm:instability}\textup{(ii)}]
By spatial translations and the orientation-preserving rotation $(x,y)\mapsto(y,-x)$, it suffices to consider $\bar\omega=a\cos x+b\cos y$, $a\ge b>0$.
Set
\[
\bar\omega_n=(a+1/n)\cos x+b\cos y.
\]
The amplitudes of $\bar\omega_n$ satisfy $a+1/n>b$. By Proposition~\ref{inst:profiles}, for each $n$ we can choose $0<c_n<1/n$ sufficiently small so that
\[
\Omega_{n,c_n}=\bar\omega_n+z_n, \qquad \mathsf Pz_n=0, \qquad \|z_n\|_{L^2(\mathbb T^2)}<1/n.
\]
The neighborhoods and constants may depend on $n$; no uniform existence interval is needed.

Define
\begin{equation}\label{inst:solutions}
\omega_{0,n}:=\Omega_{n,c_n},
\qquad
\omega_n(t,x,y):=\Omega_{n,c_n}(x,y-c_nt),
\qquad
T_n:=\frac{\pi}{c_n}.
\end{equation}
By part \textup{(i)}, each $\omega_n$ is a global smooth solution of \eqref{eq:euler} with mean-zero initial data and zero spatial mean velocity.
Since $\mathsf P$ also commutes with translations, Fourier orthogonality gives the exact identity
\begin{equation}\label{inst:time-distance}
\|\omega_n(t)-\bar\omega\|_{L^2(\mathbb T^2)}^2
=\|z_n\|_{L^2(\mathbb T^2)}^2+\frac1{2n^2}+2b^2\sin^2\!\left(\frac{c_nt}{2}\right).
\end{equation}
In particular,
\[
\|\omega_{0,n}-\bar\omega\|_{L^2(\mathbb T^2)}^2
=\|z_n\|_{L^2(\mathbb T^2)}^2+\frac1{2n^2}<\frac3{2n^2}.
\]
Moreover, $a\cos x+b\cos(y-c_nt)\in\mathcal O_{a,b}$, so translation invariance of the $L^2$ norm gives
\[
\begin{aligned}
\operatorname{dist}_2(\omega_n(t),\mathcal O_{a,b})
\le\|\omega_n(t)-[a\cos x+b\cos(y-c_nt)]\|_{L^2(\mathbb T^2)}
=\|\omega_{0,n}-\bar\omega\|_{L^2(\mathbb T^2)}.
\end{aligned}
\]
Consequently,
\[
\|\omega_{0,n}-\bar\omega\|_{L^2(\mathbb T^2)}\rightarrow0,
\qquad
\sup_{t\in\mathbb R} \operatorname{dist}_2(\omega_n(t),\mathcal O_{a,b}) \rightarrow0.
\]

At $T_n=\pi/c_n$, equation \eqref{inst:time-distance} yields
\[
\|\omega_n(T_n)-\bar\omega\|_{L^2(\mathbb T^2)}^2
=\|z_n\|_{L^2(\mathbb T^2)}^2+\frac1{2n^2}+2b^2\ge2b^2.
\]
Since $T_n>\pi n\to\infty$, these solutions prove the required individual instability with the fixed escape bound $\sqrt2\,b=\sqrt2\min\{a,b\}$, including the case $a=b$.

\end{proof}

\subsection{Questions left unresolved}\label{sec:remaining}

Our results leave the individual stability question for shear states unresolved; see Remark~\ref{rem:shear-individual}. To establish an instability result analogous to Theorem~\ref{thm:instability} for a fixed shear state $a\cos x$, $a>0$, one would need smooth Euler solutions $\omega_n$ with zero spatial mean velocity, times $T_n>0$, and a constant $\varepsilon_*>0$ independent of $n$ such that
\[
\|\omega_n(0)-a\cos x\|_{L^2(\mathbb T^2)}^2\rightarrow0,
\qquad
\|\omega_n(T_n)-a\cos x\|_{L^2(\mathbb T^2)}^2 \ge\varepsilon_*.
\]
The lower bound $\sqrt2\min\{a,b\}$ in \eqref{eq:escapeL2} tends to zero as $b\downarrow0$, so approximation by two-amplitude states does not supply such a bound. For the $y$-traveling waves used here, the identity in Remark~\ref{rem:shear-individual} gives the stronger obstruction of a constant distance from $a\cos x$.

A second question is whether the moduli in Theorem~\ref{thm:stability} are optimal along actual Euler trajectories in the cases $ab=0$ and $a=b>0$. Theorem~\ref{thm:sharpness} establishes optimality for local comparisons of equimeasurable states with equal kinetic energy. Establishing dynamical optimality would require corresponding lower bounds for states lying on the same Euler trajectory.

\bigskip
\noindent\textbf{Acknowledgments.}
F. Wang and X. Zhu were supported by NNSF of China (Grant 12471101) and Fundamental Research Funds for the Central Universities (Grant DUT26YC106).
B. Zuo was supported by the Fundamental Research Funds for the Central Universities (No. 3072026YC2402).  OpenAI tools (GPT 6 Astra and GPT 6.2 Astra) were used in language editing and manuscript preparation, including assistance with the exposition and checking notation. The authors have reviewed the manuscript and take full responsibility for all mathematical statements and proofs.

\bigskip
\noindent\textbf{Data availability.} Data sharing is not applicable to this article as no datasets were generated or analyzed during the current study.

\bigskip
\noindent\textbf{Conflicts of interest.}    The authors declare that they have no conflicts of interest.

\end{document}